\documentclass[review,onefignum,onetabnum]{siamart171218}

\usepackage{todonotes}
\usepackage{lipsum}
\usepackage{amsfonts}
\usepackage{graphicx}
\usepackage{epstopdf}
\ifpdf
  \DeclareGraphicsExtensions{.eps,.pdf,.png,.jpg}
\else
  \DeclareGraphicsExtensions{.eps}
\fi

\newsiamremark{remark}{Remark}
\newsiamremark{setting}{Setting}
\newsiamremark{hypothesis}{Hypothesis}
\crefname{hypothesis}{Hypothesis}{Hypotheses}
\newsiamthm{claim}{Claim}

\headers{NN-parametrized PDE-Constrained Optimization}{...}

\title{\textbf{Function-Space Newton Methods for Neural-Network-Parametrized PDE-Constrained Optimization}\thanks{Submitted to the editors DATE.
\funding{The work of M. Hinterm\"uller and D. Korolev was supported by the German Federal Ministry of Education and Research (BMBF) through the HybridSolver project (grant 01IS24081) M. Zeinhofer acknowledges support from an ETH
Postdoctoral Fellowship for the project ``Reliable, Efficient, and Scalable Methods for Scientific
Machine Learning''.}}}

\author{
  Michael Hinterm\"uller
    \thanks{Weierstrass Institute for Applied Analysis and Stochastics,
      10117 Berlin, Germany, and Institut f\"ur
      Mathematik, Humboldt-Universit\"at zu Berlin, 10099
      Berlin, Germany (\email{hintermueller@wias-berlin.de}).}
  \and Denis Korolev
    \thanks{Weierstrass Institute for Applied Analysis and Stochastics, 10117 Berlin, Germany
      (\email{denis.korolev@wias-berlin.de}).}
  \and Marius Zeinhofer
    \thanks{ETH Z\"urich, 8092 Z\"urich, Switzerland
      (\email{mzeinhofer@ethz.ch}).}
}

\usepackage{amsopn}

\makeatletter
\newcommand*{\addFileDependency}[1]{
  \typeout{(#1)}
  \@addtofilelist{#1}
  \IfFileExists{#1}{}{\typeout{No file #1.}}
}
\makeatother

\ifpdf
\hypersetup{
  pdftitle={NN-parametrized PDE Constrained Optimization},
  pdfauthor={...}
}
\fi

\usepackage{algpseudocode} 
\usepackage{upgreek}
\usepackage{mathtools}
\usepackage{placeins}
\usepackage{xcolor} 
\usepackage[normalem]{ulem}
\usepackage{cancel}

\newcommand\restr[2]{\ensuremath{\left.#1\right|_{#2}}}

\newsiamthm{Remark}{Remark} 
\newsiamthm{Proposition}{Proposition} 
\makeatletter
\AtBeginDocument{%
  \@ifundefined{refstepcounter@optarg}{}{%
    \def\refstepcounter@optarg[#1]#2{%
      \cref@old@refstepcounter{#2}%
      \cref@constructprefix{#2}{\cref@result}%
      \@ifundefined{cref@#1@alias}%
        {\def\@tempa{#1}}%
        {\edef\@tempa{\csname cref@#1@alias\endcsname}}%
      \expandafter\def\csname cref@#2@alias\expandafter\endcsname
        \expandafter{\@tempa}%
      \protected@edef\cref@currentlabel{%
        [\@tempa][\arabic{#2}][\cref@result]%
        \csname p@#2\endcsname\csname the#2\endcsname}}%
  }%
}
\makeatother

\nolinenumbers
\let\linenomath\relax
\let\endlinenomath\relax

\begin{document}

\maketitle


\begin{abstract}
In this work, we develop Newton and Gauss--Newton methods for solving PDE-constrained optimization problems with neural network classes. Pursuing an ``optimize-and-project'' approach, optimization algorithms are derived in an infinite-dimensional setting. Subsequently, the resulting schemes are Galerkin-projected onto the generalized tangent space of the ansatz resulting in neural network parameter updates informed by the structure of the optimality system. Particular attention is paid to the stability of the underlying function space formulations and to the preservation of this stability upon discretization. We further discuss numerical solution strategies for the resulting linear systems. Numerical experiments include elliptic optimal control problems with control and state constraints, as well as a high-dimensional semilinear elliptic control problem. The results demonstrate substantial improvements in accuracy and computational efficiency compared with first-order optimization of penalty formulations in the considered benchmarks.
\end{abstract}



\section{Introduction}

The use of neural networks in order to approximate solutions of PDEs has been investigated intensively in the past years, with promising applications in parametric and high-dimensional settings \cite{guzman2026improving, hu2024tackling, hu2025bias, korolev2026tensor, nganyu2023deep, raissi2019physics}. More recently, growing
interest has been directed toward neural methods for PDE-constrained
optimization and optimal control \cite{barry2025physics, dai2025solving, MR4920107, MR4767529, hintermuller2026hybrid,
song2024admm}. Often, whenever optimal solutions are approximated by neural networks (NNs), PINN-type objectives are devised which penalize deviations from satisfying associated Karush--Kuhn--Tucker (KKT) systems, their reduced variants, or related subproblems. The resulting minimization problems are then typically solved via first-order optimization algorithms, which, despite their success in many deep learning applications, are generally poorly suited to neural optimization involving PDEs, owing to the ill-conditioned loss functions that arise from discretizing unbounded PDE operators \cite{RyckBMB24}. 

In this work, we develop algorithms for NN-parametrized PDE-con\-strained optimization
following the principle of ``optimize-and-project'' \cite{mullerposition}. Hence, we first derive
the overall KKT system in function space and reduce its size depending on its structure. We then introduce Newton steps for the resulting (reduced) optimality system or, alternatively, Gauss--Newton steps for an associated least-squares formulation, both at the functional level. For computational tractability these steps are then projected onto the (generalized) tangent space of the nonlinearly parametrized ansatz class via a Galerkin approach.  The resulting finite-dimensional linear systems for the neural network parameter updates can be solved using direct solvers, which are more robust to ill-conditioning than gradient-related descent schemes; cf. \cite{jnini2026curvature, jnini2025gauss, muller2023achieving, nurbekyan2023efficient}.

The stability of the resulting linear systems depends on the properties of the underlying Newton and Gauss--Newton operator equations and their discretizations. In the Gauss--Newton case, the least-squares bilinear form induced by the linearized optimality system is symmetric and, whenever coercive at the functional level, it retains this property upon Galerkin projection. In contrast, the Newton scheme leads to a saddle-point problem whose continuous inf--sup stability is not necessarily preserved under Galerkin discretization in the neural tangent space. The Gauss--Newton formulation circumvents this difficulty at the expense of forming normal equations, which square the condition
number of the linearized optimality operator. This trade-off is particularly delicate in the present setting, since ill-conditioning arises not only from the neural network parametrization, but also from the structure and coupling of the underlying optimality system. To address the discrete inf--sup stability issue, we employ a function-space Schur complement approach to reformulate the Newton step; cf. \cite{schiela2014operator}. Upon suitable modification, this yields function-space updates
determined by coercive operator equations, thereby providing a stable Galerkin formulation in the neural tangent space.

The proposed (Gauss--)Newton optimization
framework is numerically realized for solving elliptic optimal control problems with control
constraints and with state constraints. 
We further investigate an
optimal control problem governed by a high-dimensional semilinear
elliptic PDE, for which we employ a randomized version of the Gauss--Newton scheme
to make the optimization computationally tractable for larger neural
networks. Our numerical experiments demonstrate that, for the
considered problems, neural network ansatz classes can be optimized
much faster and much more accurately with the proposed methods
compared to existing approaches in the literature based on penalty
formulations.



The rest of the paper is organized as follows. In Section~\ref{sec:abstract_framework} we state the abstract model problem class, derive the associated KKT system and provide reduced variants. For ease of exposition, we confine ourselves to the control-constrained case, while also studying a state-constrained example in the numerical section. Subsequently, we concentrate on functional optimization upon parametrization by neural networks in Section~\ref{sec:functional_geometry}. We prepare the design of Newton-type solvers by introducing a least-squares residual norm minimization problem in Section~\ref{sec:solver_design}. Due to the presence of control constraints and a pertinent projection operator, this problem is nonsmooth, giving rise to the nonsmooth Newton schemes discussed in the remainder of this section. The numerical realization of the solution algorithms is the subject of Section~\ref{sec:solver-design}, and test runs for control- and state-constrained problems are reported in Section~\ref{sec:numerical_tests}.

We close this section by introducing some basic notation.\\
\indent{\bf Notation} Let $X$ and $Y$ be Banach spaces. Then $X^\ast$ denotes the dual of $X$ and $\mathcal L(X,Y)$ the space of bounded linear operators from $X$ to $Y$. We write $\langle f,x\rangle_{X^\ast,X}$ for the duality pairing
between $X^\ast$ and $X$, and $ \langle u,v \rangle_H$ for the inner product
of a Hilbert space $H$. For a Fr\'echet differentiable map
$F:X\to Y$, we denote its derivative at $x\in X$ by
$DF(x)\in\mathcal L(X,Y)$.

\section{Abstract model problem class}\label{sec:abstract_framework}

Let $Y$ and $P$ be reflexive Banach spaces, and let $U$ and $H$ be Hilbert spaces. For $Y\hookrightarrow H$ with dense and continuous embedding, by identifying $H$ with its dual $H^*$ via the Riesz isometry, we consider the Gelfand triple $Y \hookrightarrow H \cong H^* \hookrightarrow Y^*$. Suppose $A:Y \to P^*$ is a linear homeomorphism. Furthermore, let $M \in \mathcal{L}(Y,H)$ and $B  \in \mathcal{L}(U,P^*)$. 

We are concerned with the following constrained optimization problem:
\begin{equation}\label{Mother problem}
    \begin{aligned}
        & 
        \text{minimize} \ J(y,u)
        := 
        \frac{1}{2}\lVert M y - y_{d} \rVert_{H}^{2} + \frac{\alpha}{2}\lVert u\rVert_{U}^{2},\quad\text{over }(y,u) \in Y\times U_{\text{ad}}, \\
        &\text{subject to} \quad Ay - Bu=f \ \  \text{in} \ \  P^{\ast}, 
    \end{aligned}
    \end{equation}
where $y_d\in H$, $f \in P^*$ are given, the parameter $\alpha>0$ is associated with the cost of the control, and $U_{\mathrm{ad}} \subseteq U$, assumed to be nonempty, closed and convex, represents the feasible controls.

By the above assumptions, the control-to-state operator $\Phi:U\to Y$, defined by $\Phi(u)=A^{-1}(Bu+f)$, is affine and continuously Fr\'echet differentiable. Moreover, we define the reduced objective $\mathcal{J}:U\to\mathbb{R}$, with $\mathcal{J}(u) := J(\Phi(u), u)$ for $u\in U$, and the reduced form of \eqref{Mother problem}:
\begin{align}\label{reduced_problem}
    &\text{minimize} \ \mathcal{J}(u),\quad\text{over }u \in U_{\text{ad}}.
\end{align}
Since $\mathcal{J}$ is non-negative (i.e., bounded from below), quadratic, uniformly convex, and weakly lower semi-continuous on $U$, and by the properties of $U_{\text{ad}}$, \eqref{reduced_problem} admits a unique solution $u^\star\in U_{\text{ad}}$. Via $\Phi:U\to Y$, also \eqref{Mother problem} admits a unique solution $(u^\star,y^\star)$ with $y^\star=\Phi(u^\star)$.

Further, by \cite{MR526427} there exists an adjoint state $p^\star\in P$ such that the solution of \eqref{Mother problem} can be equivalently characterized by
\begin{subequations}\label{OPT system}
    \begin{align}
        \text{(adjoint equation)} \quad 
        & M^{\ast} (My^{\star}-y_{d}) + A^{\ast} p^{\star} = 0, 
        && \mathrm{in} \ \  Y^{\ast}, \label{eq:adjoint} \\[0.25em]
        \text{(control optimality)} \quad 
        & ( \alpha u^\star - B^*p^\star,\, u - u^{\star} )_{U} \ge 0,
        && \forall u \in U_{\mathrm{ad}}, \label{eq:optimality} \\[0.25em]
        \text{(state equation)} \quad 
        & Ay^{\star} - B u^{\star} - f = 0,
        && \mathrm{in} \ \  P^{\ast}. \label{eq:state}
    \end{align}
\end{subequations}
Here, we use $M^*\in L(H,Y^*)$, $A^*\in L(P,Y^*)$, and
$B^*\in L(P,U)$ 
with $B^*p = \mathcal R^{-1}_U[\langle B\cdot, p \rangle_{P^*, P}]$ where $\mathcal R_U:U\to U^*$ is the Riesz isometry of $U$. 
Note that, if, given $u\in U$, $(y,p)\in Y\times P$ satisfies \eqref{eq:adjoint} and \eqref{eq:state}, i.e. $y=\Phi(u)$ and analogously for $p=\Psi(u)$ with $\Psi$ the solution map associated with \eqref{eq:adjoint}, then
\begin{equation*}
    \nabla\mathcal J(u) = \alpha u - B^*\Psi(u)=\alpha u - B^*p.
\end{equation*}
%
Hence, the variational inequality (VI) \eqref{eq:optimality} 
can be equivalently written as
\begin{align}\label{control formula}
    u^{\star} 
    =
    \mathcal{P}_{U_{\mathrm{ad}}}\big( u^{\star} - \sigma \nabla \mathcal{J}(u^{\star}) \big) \overset{\sigma = \frac{1}{\alpha}}{=} 
    \mathcal{P}_{U_{\mathrm{ad}}}(\alpha^{-1} B^{\ast}p^{\star}),
\end{align}
where $\mathcal P_{U_{\mathrm{ad}}}$ denotes the orthogonal projection onto $U_{\mathrm{ad}}$, $\sigma>0$ is arbitrary, but fixed, and the choice $\sigma=\alpha^{-1}$ yields the second equality. The presence of $\mathcal{P}_{U_{\text{ad}}}$ renders \eqref{control formula} a nonsmooth operator equation which is semismooth for $\sigma=\alpha^{-1}$; compare, e.g., \cite{hintermuller2002primal,MR5011103}. From here onwards let $\sigma=\alpha^{-1}$.
Plugging \eqref{control formula} into \eqref{eq:state}
we arrive at 
\begin{equation}\label{reduced system}
    \begin{aligned}
        M^{\ast} (My^{\star}-y_{d}) + A^{\ast} p^{\star} &= 0
        && \mathrm{in} \ \  Y^{\ast}, \\[0.25em]
        Ay^{\star} - B \, \mathcal{P}_{U_{\mathrm{ad}}}(\alpha^{-1} B^{\ast}p^{\star}) - f &= 0
        && \mathrm{in} \ \  P^{\ast},
    \end{aligned}
\end{equation}
which defines a nonlinear and non-smooth system of equations for $(y^{\star}, p^{\star})$. 
%
In order to write this more compactly, let $W \coloneqq Y \times P$, $w=(y,p)\in W$, and define the residual operator $R : W \to W^{\ast}$ with
\begin{equation}\label{residual}
    R(w)
    = \begin{bmatrix}
    R_{1}(w) \\[0.5em] 
    R_{2}(w)
    \end{bmatrix} 
    := 
    \begin{bmatrix} 
    M^\ast (M y- y_{d}) + A^{\ast} p \\[0.5em] 
    Ay - B\, \mathcal{P}_{U_{\mathrm{ad}}}(\alpha^{-1}B^{\ast} p) - f 
    \end{bmatrix}.
\end{equation}

The notion of {\it slant} or {\it Newton differentiability} \cite{hintermuller2002primal}
provides a suitable generalized derivative concept for $R$ in the context of the algorithmic development in this work. It is connected to semismoothness of a mapping and allows for a local convergence analysis of Newton-type algorithms.
In order to be specific, we
study this in the following concrete setting: Let $U=L^2(\Omega)$ for some set $\Omega\subset\mathbb R^d$, $d\in\mathbb{N}$, and 
$$
U_{\text{ad}}:=\{u\in U: u_a \le u \le u_b \text{ almost everywhere (a.e.) in }\Omega\},
$$
with $u_a, u_b\in L^\infty(\Omega)$ and $u_a\leq u_b$. Then, for $v\in U$ the projection is given by
\begin{align}\label{proj formula bilateral}
    \big(\mathcal{P}_{U_{\mathrm{ad}}}(v)\big)(x) = \min \big \{u_b(x), \, \max \{u_a(x), v(x) \}\big \},
\end{align}
for $x\in\Omega$. It is known that $\mathcal{P}_{U_{\text{ad}}}:L^r (\Omega)\to L^2(\Omega)=U$, with $r>2$, is Newton differentiable; see \cite{hintermuller2002primal}. Elements of the potentially set-valued Newton differential $\partial\mathcal{P}_{U_\text{ad}}(v) $ can be defined pointwise in our concrete setting as follows: Let $G_v\in \partial \mathcal{P}_{U_\text{ad}}(v)$ for $v\in L^r(\Omega)$, then
\begin{align}\label{set valued derivative}
G_v(x)=
\begin{cases}
0,   & v(x) \notin [u_a(x),u_b(x)], \\
1,   & v(x) \in (u_a(x),u_b(x)), \\
\zeta,   & v(x) \in \{u_a(x),u_b(x)\},
\end{cases}
\end{align}
for any $\zeta\in\mathbb{R}$. We note that in contrast to \cite{hintermuller2002primal} the differential in \cite{MR2839219} is constructed in a pointwise fashion from Clarke's generalized derivative. This limits $\zeta$ in \eqref{set valued derivative} to $\zeta\in [0,1]$.
For $v: = \alpha^{-1} B^{\ast}p$,  \eqref{set valued derivative} with $\zeta=0$ admits the characteristic function
\begin{align}
\chi_{{\mathcal I}_p}(x) =
\begin{cases}
0, & x \in  {\mathcal A}_p, \\
1, & x \in {\mathcal I}_p,
\end{cases}
\end{align}
of the inactive set
\begin{align}
\mathcal I_p := \big \{ x\in\Omega : u_a(x) < \alpha^{-1}B^\ast p(x) < u_b(x) \big \},
\end{align}
and $\mathcal{A}_p:= \Omega \setminus \mathcal {I}_p$ denotes the active set. The Newton derivative of the residual can now be computed and represents a perturbed saddle point operator which is given by
\begin{align}\label{saddle point op}
DR(w) = \begin{bmatrix}
D_{y}R_{1}(y,p) & D_{p}R_{1}(y,p) \\ 
D_{y}R_{2}(y,p) & D_{p}R_{2}(y,p)
\end{bmatrix} = \begin{bmatrix}
M^{\ast}M & A^\ast \\ 
A & - C(p)C(p)^{\ast}
\end{bmatrix},
\end{align}
where $C(p) := B\, \alpha^{-1/2}\, \chi_{{\mathcal I}_p}$, with $C(p) \in \mathcal{L}(U,P^{\ast})$ and its adjoint $C(p)^{\ast} \in \mathcal{L}(P,U)$ defined by $C(p)^{\ast}= \alpha^{-1/2}\, \chi_{{\mathcal I}_p}B^{\ast}$ with $C(p)C(p)^{\ast} = \alpha^{-1} B\chi_{{\mathcal I}_p}B^{\ast}$. Note that the latter operator scales with the control cost $\alpha$, which worsens the conditioning of \eqref{saddle point op} as $\alpha \downarrow 0$.  

\section{Neural-network-based parametrization and geometry}\label{sec:functional_geometry}

Next we prepare our approximation via parametrization. While the latter in our context is primarily by neural networks, we nevertheless keep the discussion more general. In any case, the parametrization of state and adjoint state leads to a nonlinear dependence on the parameters. In the case of smooth parameterizations, however, we may rely on local linearizations which turn out useful in the development of Newton-type solvers.

\subsection{Quasi-matrices} We introduce quasi-matrices to formalize operations between (differential) operators and geometric objects such as push-forwards and pull-backs, making the calculus resemble standard matrix operations. 

A quasi-matrix $Q : \mathbb{R}^{n} \rightarrow H$ is a linear operator of the form
\begin{align}
Q = \begin{bmatrix} q_{1} & \!\!\!\cdots\!\!\! & q_{n} \end{bmatrix}, \quad  Qv = \sum_{i=1}^{n} v_i \, q_i, \quad \text{with }v \in \mathbb{R}^n, \   q_i \in H.
\end{align}
Clearly, $\mathrm{ran} \, Q = \mathrm{span}\{q_1,\dots,q_n\}$ is a subspace of $H$ with $\dim \mathrm{ran} \, Q \leq n$. For a linear operator $T : H \to H$, the product with $Q$ can be defined column-wise as
\begin{align}
TQ = \begin{bmatrix} Tq_{1} & \!\!\!\cdots\!\!\! & Tq_{n} \end{bmatrix},
\end{align}
which is again a (column) quasi-matrix. The adjoint of $Q$ has the canonical form 
\begin{align}
Q^{\ast}f = \begin{bmatrix}
\langle f, q_{1} \rangle_{H}  & \!\!\!\cdots\!\!\! & \langle f, q_{n} \rangle_{H}
\end{bmatrix}^{\top}, 
\end{align}
which satisfies the following standard duality relation for all $v \in \mathbb{R}^{n}$ and $f \in H$: 
\begin{align}\label{duality pairing qm}
\langle f, Q v \rangle_{H} = \langle  Q^{\ast}f, v \rangle_{\mathbb{R}^{n}}.
\end{align}
In fact, $Q^{\ast}$ is itself a quasi-matrix with functionals as rows. In addition, we have
\begin{align}
(TQ)^* f = \begin{bmatrix}
\langle f, Tq_{1} \rangle_{H}  & \!\!\!\cdots\!\!\!
&\langle f, Tq_{n} \rangle_{H}
\end{bmatrix}^{\top}, 
\end{align}
In particular, applying $(TQ)^{\ast}$ to $AQ = \begin{bmatrix}  Aq_{1}& \!\!\!\cdots\!\!\! & A q_{n} \end{bmatrix}$ yields $(TQ)^{\ast} \, AQ \in \mathbb{R}^{n \times n}$ with
\begin{align}\label{generic Gramm matrix}
((TQ)^{\ast} \, AQ)_{ij}  = \langle Aq_{j} , Tq_{i} \rangle_{H},
\end{align}
which is a finite-dimensional matrix of a structure which will appear repeatedly throughout the remainder of this paper.

\subsection{Geometric formalism}
In the following, we introduce several geometrically motivated objects for nonlinear optimization, along with their numerical realization. We aim to approximate the state–adjoint pair $w=(y,p)$ by a differentiable parametric nonlinear model 
$w_{\xi}=(y_{\theta}, p_{\psi})$, where $\xi:=(\theta,\psi)\in \mathbb{R}^{N}$ with 
$N = N_y + N_p$ denotes the set of parameters to be determined. For the state and the adjoint state, we consider the following model spaces:
\begin{align}
\mathcal{M}_\theta := \{y_\theta : \theta \in \mathbb{R}^{N_{y}}\} \subset Y,
\qquad
\mathcal{M}_\psi := \{p_\psi : \psi \in  \mathbb{R}^{N_{p}}\} \subset P .
\end{align}
Since the parametric model $w_{\xi}$ is vectorial, the associated model space is
\begin{align}\label{NN model}
\mathrm{ran} \, \mathcal{P}: = \mathcal{M}_{\xi}
=
\{(y_\theta,p_\psi) : y_\theta \in \mathcal{M}_\theta,\; p_\psi \in \mathcal{M}_\psi \}
\subset W,
\end{align}
where $\mathcal{P} : \mathbb{R}^{N_{y}} \times \mathbb{R}^{N_{p}} \rightarrow W$ is the parametrization map. Since functions in the ansatz space \eqref{NN model} depend nonlinearly on the parameters, the model spaces are nonlinear as well. However, assuming differentiability of $\mathcal{P}$, a local linear structure can be obtained by linearization of the parameter map.  For this, consider the differential of the parametric model 
$D\mathcal{P}(\xi) : \mathbb{R}^{N} \rightarrow W$
at $\xi$ as the linear map
\begin{align}\label{push forward}
D\mathcal{P}(\xi) =
\begin{bmatrix}
\mathrm{d}y_{\theta} & 0 \\
0 & \mathrm{d}p_{\psi}
\end{bmatrix},
\end{align}
where the differentials
$\mathrm{d}y_{\theta}: \mathbb{R}^{N_y} \rightarrow Y$ and
$\mathrm{d}p_{\psi}: \mathbb{R}^{N_p} \rightarrow P$
are represented by the quasi-matrices
\begin{align}
\mathrm{d}y_{\theta} =
\begin{bmatrix}
\partial_{\theta_1} y_{\theta} & \!\!\!\cdots\!\!\! & \partial_{\theta_{N_y}} y_{\theta}
\end{bmatrix},
\qquad
\mathrm{d}p_{\psi} =
\begin{bmatrix}
\partial_{\psi_1} p_{\psi} & \!\!\!\cdots\!\!\! &  \partial_{\psi_{N_p}} p_{\psi}
\end{bmatrix}.
\end{align}
For the ease of notation, below we use $\mathcal{M}=\mathcal{M}_\xi$.
Then the associated generalized tangent spaces are defined as follows:
\begin{equation}
\begin{aligned}
T_\theta\mathcal{M}
:= \operatorname{ran}\,\mathrm{d}y_\theta
= \underset{1 \leq i  \leq N_y}{\operatorname{span}}
\left\{ \partial_{\theta_i} y_\theta \right\}, \quad 
T_\psi\mathcal{M}
:= \operatorname{ran}\,\mathrm{d}p_\psi
= \underset{1 \leq j \leq N_p}{\operatorname{span}}
\left\{ \partial_{\psi_j} p_\psi \right\}.
\end{aligned}
\end{equation}
Consequently, the generalized tangent space of the product model is given by
\begin{align}\label{TS model}
T_{\xi}\mathcal{M}
=
T_\theta\mathcal{M} \times T_\psi\mathcal{M}
=\underset{\scriptsize\begin{aligned}&1\leq i\leq N_y\\&1\leq j\leq N_p\end{aligned}}{\operatorname{span}}\{(\partial_{\theta_i}y_\theta,0),(0,\partial_{\psi_j}p_\psi) \}.
\end{align}
For the differentials, we define their respective adjoint operators $\mathrm{d}p_\psi^* \in \mathcal{L}(\mathcal{Q}_{1}, \mathbb{R}^{N_p})$ and $\mathrm{d}y_\theta^* \in \mathcal{L}(\mathcal{Q}_{2}, \mathbb{R}^{N_y})$, where $\mathcal{Q}_{1}:=(\mathrm{ran} \, R_{1}, \lVert \,\cdot \, \rVert_{\mathcal{Q}_{1}})$ and $\mathcal{Q}_{2}:=(\mathrm{ran} \, R_{2}, \lVert \,\cdot \, \rVert_{\mathcal{Q}_{2}})$,  as the following quasi-matrices 
\begin{equation*}
\begin{aligned}
\mathrm{d}p_\psi^{\ast} 
=
\begin{bmatrix}
\langle \cdot,\partial_{\psi_1}p_\psi\rangle_{\mathcal{Q}_{1}}
&
\!\!\! \! \cdots\!\!\!\!
&
\langle \cdot,\partial_{\psi_{N_p}}p_\psi\rangle_{\mathcal{Q}_{1}}
\end{bmatrix}^{\top}, \ \ 
\mathrm{d}y_\theta^{\ast} 
=
\begin{bmatrix}
\langle \cdot,\partial_{\theta_1}y_\theta\rangle_{\mathcal{Q}_{2}}
&
\!\!\!\! \cdots\!\!\!\!
&
\langle \cdot,\partial_{\theta_{N_y}}y_\theta\rangle_{\mathcal{Q}_{2}}
\end{bmatrix}^{\top}.
\end{aligned}
\end{equation*}
The adjoint of the overall parametrization is then given by
\begin{align}
D\mathcal{P}(\xi)^{\ast} = \begin{bmatrix}
\mathrm{d}y_{\theta}^{\ast} & 0 \\
0 & \mathrm{d}p_{\psi}^{\ast}
\end{bmatrix}.
\end{align}
In the numerical implementation of neural-network–based algorithms, the functions and integrals are typically discretized by using a collocation-point method or quadrature rules. For integrals with integrands $f \in C(\bar{\Omega})$, this leads to the approximation
\begin{align*}
\int_{\Omega} f(x) \, dx \approx \sum_{i=1}^{S} \omega_{i} \, f(x^{(i)}),
\end{align*}
where $\{x^{(i)}\}_{i=1}^{S} \subset \Omega$ is a set of collocation (or quadrature) points, and $\{\omega_{1}, \dots, \omega_{S}\}$ is a set of corresponding weights.  We define the associated collocation operator by
\begin{equation}\label{collocation op}
\begin{aligned}
\mathrm{ev}_S : C(\bar{\Omega}) \to \mathbb{R}^S, 
\quad 
f \mapsto \mathrm{ev}_S \,f : = \begin{bmatrix} \, f(x^{(1)}) & \!\!\!\cdots\!\!\! & f(x^{(S)}) \, \end{bmatrix}^{\top},
\end{aligned}
\end{equation}
and a quadrature weight matrix by $\mathcal{W}: = \operatorname{diag}(\omega_1,\dots,\omega_S) \in \mathbb{R}^{S \times S}$. Composing the differential with the collocation operator yields
\begin{align}
\mathrm{J}(\xi)
= \begin{bmatrix}
\mathrm{J}_{y}(\theta)& 0 \\
0 & \mathrm{J}_p(\psi)
\end{bmatrix}: = \begin{bmatrix}
\mathrm{ev}_S \circ \mathrm{d}y_{\theta} & 0 \\
0 & \mathrm{ev}_S \circ \mathrm{d}p_{\psi} 
\end{bmatrix},
\end{align}
where $\mathrm{J}_{y}(\theta)\in \mathbb{R}^{S \times N_{y}}$, $\mathrm{J}_{p}(\psi) \in \mathbb{R}^{S \times N_{p}}$ with $(\mathrm{J}_{y}(\theta))_{ij} = \partial_{\theta_{j}}y_{\theta}(x^{(i)})$ and $(\mathrm{J}_{p}(\psi))_{ij} = \partial_{\psi_{j}}p_{\psi}(x^{(i)})$. Furthermore, for a linear operator $T:Y\to Y$ we have
\begin{align}\label{eq:collocated_diff}
\mathrm{J}_{Ty}(\theta) := \mathrm{ev}_S \circ T \mathrm{d}y_{\theta}, \quad\text{with } (\mathrm{J}_{Ty}(\theta))_{ij}= T
 \partial_{\theta_{j}}y_{\theta}(x^{(i)}).  
\end{align}
We note that for smooth parameterizations we have $T
\, \partial_{\theta_{j}}y_{\theta}(x^{(i)}) = 
\partial_{\theta_{j}} T y_{\theta}(x^{(i)})$. 

After collocation, the duality pairing is replaced by a quadrature-weighted Euclidean inner product
\begin{align}
\mathrm{f}^{\top} \mathcal{W} \, \mathrm{J}_{y}(\theta)\delta \theta = (\mathrm{J}_{y}(\theta)^{\top}  \mathcal{W} \mathrm{f})^{\top} \delta \theta, \quad \mathrm{g}^{\top} \mathcal{W}\, \mathrm{J}_{p}(\psi) \delta \psi = (\mathrm{J}_{p}(\psi)^{\top}  \mathcal{W}\mathrm{g})^{\top} \delta \psi,
\end{align}
with $\mathrm{f},\mathrm{g}\in\mathbb{R}^S$, $\delta\theta\in\mathbb{R}^{N_y}$ and $\delta \psi\in\mathbb{R}^{N_p}$,
which agrees with the quadrature-consistent discrete counterparts of the pull-back operators: 
\begin{align}
(\mathrm{ev}_{S} \circ \mathrm{d}y_{\theta})^{\ast}=  \mathrm{J}_{y}(\theta)^{\top}  \mathcal{W}, \quad (\mathrm{ev}_{S} \circ \mathrm{d}p_{\psi})^{\ast}: =  \mathrm{J}_{p}(\psi)^{\top}  \mathcal{W}.
\end{align}
In particular, we have $\mathcal{W} = \frac{|\Omega|}{S} \mathrm{I}$ for the Monte--Carlo discretization, where $\mathrm{I} \in \mathbb{R}^{S\times S}$ denotes the identity matrix.

\subsection{Functional optimization}



Our goal is to solve the KKT system $R(w) = 0$ in situations where $w=(y, p)$ is approximated by neural networks yielding $(y_\theta, p_\psi)$. 
In this vein, given a current approximation $w_k\in W$ of the solution $w^\star$, let $\delta w_k\in W$ denote an update direction such that
    $w_{k+1} = w_k + \delta w_k$.
We are particularly interested in situations where $\delta w_k$ is generated by (generalized) Newton-type methods. 
In this case, we have
\begin{equation*}
    w_{k+1} = w_k - T_{w_k}^{-1}\ell_{w_k},
\end{equation*}
where $T_{w_k}:W \to W^*$ is a linear homeomorphism, $\ell_{w_k} \in W^*$, and the update direction $\delta w_k = -T_{w_k}^{-1}\ell_{w_k}$ is implicitly given as the solution of a linear operator equation. We consider the two choices
\begin{align}\label{eq:T-choices}
(T_{w_k},\ell_{w_k})
=
\begin{cases}
\bigl(DR(w_k),R(w_k)\bigr),
\\[0.2em]
\bigl(DR(w_k)^\ast DR(w_k),DR(w_k)^\ast R(w_k)\bigr),
\end{cases}
\end{align}
which are associated with a {\it semismooth Newton} and a {\it Gauss--Newton method}, respectively. Here, $DR(w_k)$ is the element of the Newton differential of $R$ at $w_k$ defined in \eqref{saddle point op}. In connection with our neural network parameterization, we Galerkin-project it onto the tangent space $T_{\xi}\mathcal M$. This assumes that the current iterate is given via a neural network such that $w_k =w_{\xi_k} = (y_{\theta_k}, p_{\psi_k})$ and turns the infinite-dimensional problem into a matrix equation in the tangent space associated with the neural network parameterization. Concretely, we seek an update $\delta w_{\xi_k} \in T_{\xi_k}\mathcal{M}$
in the tangent space, i.e., $\delta w_{\xi_k} = D\mathcal{P}(\xi_k)\,\delta\xi_k$
with coefficients
$\delta\xi_k = 
[\delta\theta_k,
\delta\psi_k ]^\top
\in \mathbb{R}^{N}$,
satisfying the Galerkin condition
\begin{align}\label{abstract Galerkin condition}
\langle T_{w_{\xi_k}} \delta w_{\xi_k},\, v \rangle_{W^\ast, W}
= - \langle \ell_{w_{\xi_k}},\, v \rangle_{W^\ast, W},
\qquad \forall\, v \in T_{\xi_k}\mathcal{M}.
\end{align}
Expanding in the spanning directions of $T_{\xi_k}\mathcal{M}$ and testing
against the same directions yields the finite-dimensional linear system
\begin{align}\label{abstract tangent system}
    \mathrm{G}(\xi_k)\, \delta\xi_k
    = -D\mathcal{P}(\xi_k)^\ast\ell_{w_{\xi_k}},
    \quad\text{with }
    \mathrm{G}(\xi_k) &:= D\mathcal{P}(\xi_k)^\ast\, T_{w_k}\, D\mathcal{P}(\xi_k),
\end{align}
and $\mathrm{G}(\xi_k) \in \mathbb{R}^{N \times N}$. The parameter update is then
\begin{align}\label{abstract parameter update}
    \xi_{k+1}
    =
    \xi_k
    + \eta_k
    \delta\xi_k,
\end{align}
where $\eta_k > 0$ denotes a step size. We note that computing the above update in practice requires a quadrature approximation of the integrals appearing in the (quasi)matrices and load vectors in \eqref{abstract tangent system}.

For both choices in \eqref{eq:T-choices}, the linear algebra of the parameter update in \eqref{abstract parameter update} inherits the
structure of the functional operator $T_{w_k}$. In fact, well-posedness and conditioning of
\eqref{abstract tangent system} are governed by the operator on the continuous level (i.e. in $W$),
restricted to the tangent space, rather than by an ad hoc parameter-space metric.

\begin{remark}
Here, we do not work with the reduced problem \eqref{reduced_problem}: evaluating
$\nabla\mathcal J$ costs a state and an adjoint solve for $U_{\text{ad}} \subseteq U = L^{2}(\Omega)$, and application of
the reduced Hessian one more of each \cite{hinze2008optimization}, recurring at
every inner iteration since the Hessian is never assembled. For neural network
ansatz classes each solve is a nonlinear least-squares problem in the parameters;
a reduced Newton step therefore nests training problems within training problems,
whereas a Newton step for \eqref{reduced system} needs only a projection onto
$T_\xi\mathcal M$.
\end{remark}

\section{Solver design}\label{sec:solver_design}
Algorithmically, we pursue here mainly two avenues: nonsmooth Newton methods applied directly to $R(w)=0$ and a Gauss--Newton scheme, respectively. For the latter a (continuous) least-squares approach to solving $R(w)=0$ is the starting point. PINNs, on the other hand, reduce the continuous least squares approach to one in parameter space. This typically renders the associated minimization problem highly nonlinear and nonconvex. We start with the latter perspective.

\subsection{Least-squares approach}
We first revisit the vanilla PINN approach for solving PDE-constrained optimization problems, as some of the associated derivations may be instructive, helping efficient implementations. 

Within the PINN framework, 
one seeks to approximate $(y^\ast,p^\ast)$ via
a least-squares approach for finding the root of $R$ in \eqref{residual}. The associated quadratic energy reads 
\begin{equation}\label{PINN energy}
\begin{aligned}
E(w):=\frac{1}{2}\lVert R(w) \rVert_{\mathcal Q}^2  =\frac{1}{2}\lVert{M^\ast (M y- y_{d}) + A^{\ast} p} \rVert_{\mathcal Q_{1}}^2 \\
\, + \, \frac{1}{2}\lVert Ay - B\, \mathcal{P}_{U_{\mathrm{ad}}}(\alpha^{-1}B^{\ast} p) - f \rVert_{\mathcal Q_{2}}^2 ,
\end{aligned}
\end{equation}
where $\mathcal{Q}=\mathcal{Q}_1\times\mathcal{Q}_2$ denotes a suitable range space. We note that a minimum-regularity-context for the solution of $R(w)=0$ typically dictates $\mathcal{Q}=W^*$, which, in many practical applications with partial differential operators, involves the dual of a suitable Sobolev space.
In such a situation, the evaluation of the norm in \eqref{PINN energy} may be expensive in its own right, frequently requiring the solution of yet another PDE. Lifting $\mathcal{Q}$ deliberately into a higher regularity space in order to avoid the latter drawback will, in general, not be consistent with asymptotic studies under parameterization refinements. Sometimes, however, given sufficiently regular data, the operator equation (or PDE) in the constraint set of \eqref{Mother problem} may yield higher solution (i.e., state) regularity, allowing for choices of $\mathcal{Q}$ for which $\|\cdot\|_{\mathcal{Q}}^2$ is easier to evaluate while retaining asymptotic consistency. In numerical practice, an example for such a desirable choice is $\mathcal{Q}:=L^2(\Omega)\times L^2(\Omega)$. We adopt the latter here. The choice of other feasible norms is an active area of research; cf. \cite{monsuur2025quasi, taylor2025deep, yu2022gradient}.

Upon restricting the minimization of \eqref{PINN energy} to a NN model class \eqref{NN model}, $w$ is parametrized by $\xi$.
The associated minimization problem becomes
\begin{align}\label{PINN loss}
\text{minimize} \quad \mathcal{L}(\xi): = E(w_{\xi}),\quad\text{over }\xi \in \mathbb{R}^{N}.
\end{align}
Using the collocation operator \eqref{collocation op}, we define the
discrete residual vector
\begin{align}\label{discrete residual vector}
\mathcal{R}(\xi)
:=
\begin{bmatrix}
\mathrm{ev}_S R_1(w_{\xi})\\
\mathrm{ev}_S R_2(w_{\xi})
\end{bmatrix}
\in\mathbb R^{2S},
\end{align}
where
$(\mathrm{ev}_S R_j(w_{\xi}))_i
=R_j(w_{\xi})(x^{(i)})$, $j\in\{1,2\}$ and $i\in\{1,\ldots,S\}$.
Approximating the residual norm by quadrature then yields
\begin{align}\label{empirical loss}
\mathcal{L}(\xi)
\approx
\frac12\mathcal R(\xi)^\top\mathcal W\,\mathcal R(\xi)
=:\widehat{\mathcal L}(\xi),
\end{align}
where $\widehat{\mathcal L}(\xi)$ denotes the empirical loss.  
The Newton derivative
\begin{align}\label{PINN gradient}
D_{\xi} \widehat{\mathcal{L}}(\xi) = \begin{bmatrix}
\nabla_{\theta} \widehat{\mathcal{L}}(\xi) & D_{\psi} \widehat{\mathcal{L}}(\xi)
\end{bmatrix}^{\top}
\end{align}
is typically computed using reverse-mode automatic differentiation (AD). This perspective on optimizing PINNs fits naturally into the ``first-discretize-then-optimize'' setting, since the energy functional is first discretized in order to compute the gradient of the empirical loss.

From the ``optimize-and-project'' perspective, we first compute the generalized derivative of \eqref{PINN energy}, and then discretize it in the tangent space \eqref{TS model}, followed by the application of the collocation point operator \eqref{collocation op}. An element of the Newton differential of $E$ is characterized by
\begin{align}\label{PINN derivative}
\langle DE(w),\delta w\rangle_{W^{\ast}, W}
=
\langle R(w),DR(w)\delta w\rangle_{\mathcal{Q}}
=
\langle DR(w)^\ast R(w),\delta w\rangle_{W^{\ast}W}.
\end{align}
Thus, $DE(w)=DR(w)^\ast R(w)$. By discretizing it using neural networks, i.e., by restricting $DE(w)$ to the model class \eqref{NN model} and applying the pull-back mapping to the resulting $DE(w_{\xi})$, we obtain
\begin{equation*}
\begin{aligned}
D\mathcal{P}(\xi)^{\ast}  DE(w_{\xi}) &= \begin{bmatrix}
\mathrm dy_\theta^\ast &\! 0 \\
0 &\! \mathrm dp_\psi^\ast
\end{bmatrix} \begin{bmatrix}
M^{\ast} M &\!  A^{\ast} \\
A &\! - C(p_{\psi})C(p_{\psi})^{\ast}
\end{bmatrix} \begin{bmatrix}
R_{1}(w_{\xi })\\
R_{2}(w_{\xi })
\end{bmatrix} = D \mathcal{L}(\xi),
\end{aligned}
\end{equation*}
where $D\mathcal{L}(\xi)$ has two block components given as
\begin{equation}\label{first-order gradient}
\begin{aligned}
\nabla_{\theta} \mathcal{L}(\xi) &= \big(M^{\ast}M \, \mathrm{d} y_{\theta} \big)^{\ast}\, R_{1}(w_{\xi}) + \big(A \, \mathrm{d}y_{\theta} \big)^{\ast}R_{2}(w_{\xi}), \\
D_{\psi} \mathcal{L}(\xi) & = \big (A^{\ast} \, \mathrm{d}p_{\psi} \big)^{\ast}\, R_{1}(w_{\xi}) - \big( C(p_{\psi})C(p_{\psi})^{\ast} \, \mathrm{d}p_{\psi} \big)^{\ast}R_{2}(w_{\xi}).
\end{aligned}
\end{equation}
Discretizing via collocation points yields
\begin{equation}\label{PINN gradient components}
\begin{aligned}
\nabla_{\theta} \widehat{\mathcal{L}}(\xi)
&=
\mathrm{J}_{M^{\ast}My}^{\top} \mathcal{W} \mathcal{R}_{1}(\xi)
+ \mathrm{J}_{Ay}^{\top} \mathcal{W} \mathcal{R}_{2}(\xi),
\\[0.1em]
D_{\psi} \widehat{\mathcal{L}}(\xi)
&=
\mathrm{J}_{A^{\ast}p}^{\top} \mathcal{W} \mathcal{R}_{1}(\xi)
- \mathrm{J}_{C(p_{\psi})C(p_{\psi})^{\ast}p}^{\top} \mathcal{W} \mathcal{R}_{2}(\xi).
\end{aligned}
\end{equation}
where $C(p_\psi)$ is held fixed, i.e., $(\mathrm J_{C(p_\psi)C(p_\psi)^\ast p})_{ij}=[C(p_\psi)C(p_\psi)^\ast\partial_{\psi_j}p_\psi](x^{(i)})$. The gradient \eqref{PINN gradient components} coincides with \eqref{PINN gradient}, provided that the Monte Carlo discretization is employed. Thus, instead of computing the Newton derivative in \eqref{PINN gradient} via AD, it may also be obtained directly from \eqref{PINN gradient components}. By setting $\delta \xi_{k} := - D \widehat{\mathcal{L}}(\xi_{k})$, we recover the Newton derivative based update \eqref{abstract parameter update}.



\subsection{Semismooth Newton method}

At the infinite-dimensional level, a nonsmooth version of Newton's method computes an update $d_k= (\delta y_{k}, \delta p_{k})$ by solving the following linearized operator equation 
\begin{align}\label{Newton update}
DR(w_{k})d_{k} = - R(w_{k}).
\end{align}
In variational form \eqref{Newton update} reads
\begin{align}\label{Newton variational equation}
\mathcal{A}^{\mathrm{N}}[w_{k}](d_{k}, v) = -\langle R(w_{k}), v\rangle_{W^{\ast}, W}, \qquad  \forall v\in W,
\end{align}
where the bilinear form $\mathcal{A}^{\mathrm{N}}[w_k]: W \times W \rightarrow \mathbb{R}$ is given by
\begin{align}\label{Newton form}
\mathcal{A}^{\mathrm{N}}[w_{k}](d, v): =\langle  DR(w_{k}) d, v \rangle_{W^{\ast}, W}.
\end{align}
Problem~\eqref{Newton variational equation} is a generalized saddle point
problem, and its well-posedness can be established using the general theory of
linear saddle point problems \cite{boffi2013mixed}. First, recall that $A: Y \rightarrow P^{\ast}$ is an isomorphism. Therefore, the usual Brezzi
``coercivity on kernel'' condition, which for \eqref{saddle point op} requires $M^\ast M$ to be coercive on $\ker A$, is vacuous in the present setting, as $\ker A = \{ 0\}$. Moreover, for every fixed $q\in P$, we have
\begin{align}\label{eq:sup-condition}
\underset{v \in Y \setminus \{0\}}{\sup} \frac{\langle Av , q\rangle_{P^{\ast},P}}{\lVert v \rVert_{Y}} = \underset{v \in Y \setminus \{0\}}{\sup} \frac{\langle A^{\ast}q , v\rangle_{Y^{\ast},Y}}{\lVert v \rVert_{Y}} = \lVert A^{\ast} q\rVert_{Y^{\ast}}.
\end{align}
Since $A^\ast:P\to Y^\ast$ is a bounded linear isomorphism, it follows that 
\begin{align}
\|A^\ast q\|_{Y^\ast} \geq \beta_A\|q\|_P, \qquad  \beta_A:= \|A^{-\ast}\|_{\mathcal{L}(Y^\ast,P)}^{-1} >0.
\end{align}
Combining this estimate with \eqref{eq:sup-condition} yields the continuous
inf-sup condition
\begin{align}\label{eq:inf-sup condition}
\underset{q \in P \setminus \{0 \}}{\inf} \,\underset{v \in Y \setminus \{0 \}}{\sup} \frac{\langle Av , q\rangle_{P^{\ast},P}}{\lVert v \rVert_{Y} \lVert q \rVert_{P}} \geq \beta_{A}>0. 
\end{align}
Hence, \eqref{Newton variational equation} satisfies the continuous LBB condition required for its well-posedness. We note that by the closed range theorem, \eqref{eq:inf-sup condition} is equivalent to the surjectivity of $A$, i.e., the constraint qualification ensuring the existence of $p^{\star}$ in \eqref{OPT system}. The above inspection is nonetheless instructive, as the isomorphism property of $A$ reduces the inf-sup condition to
the boundedness of $A^{-\ast}$ and renders the coercivity of the Schur complement almost immediate.

For the neural network parameterization, we perform a Galerkin projection of $d_{k}$ onto $T_{\xi_{k}}\mathcal{M}$ using the bilinear form. Specifically, we seek $d_{{\xi_{k}}} \in T_{\xi_{k}}\mathcal{M}$ such that 
\begin{align}\label{Newton discrete problem}
\mathcal{A}^{\mathrm{N}}[w_{\xi_{k}}](d_{{\xi_{k}}},\,
v_{{\xi_{k}}}) = -\langle R(w_{k}), v_{{\xi_{k}}} \rangle_{W^{\ast}, W}, \qquad \forall{v_{{\xi_{k}}}} \in T_{\xi_{k}}\mathcal{M}.
\end{align}
Expanding $d_{{\xi_{k}}} \in T_{\xi_{k}}\mathcal{M}$ in the spanning directions $(\partial_{\theta_i}y_{\theta_{k}},0)$ and $(0,\partial_{\psi_j}p_{\psi_{k}})$ and testing against the latter functions yields the finite-dimensional linear system for the expansion coefficients:
\begin{align}\label{discrete newton system}
\mathrm{G}^{\mathrm{N}}(\xi_{k}) \delta \xi_{k} = - D\mathcal{P}(\xi_k)^\ast R(w_{\xi_{k}}).
\end{align}
Here, the matrix $\mathrm{G}^{\mathrm{N}}(\xi_{k}) \in \mathbb{R}^{N \times N}$ is given by 
\begin{align}
\mathrm{G}^{\mathrm{N}}(\xi_{k}) = D\mathcal{P}(\xi_k)^\ast DR(w_k)
D\mathcal{P}(\xi_k).
\end{align}
After discretizing the duality pairing by quadrature rules or Monte Carlo sampling, the system \eqref{discrete newton system} can in principle be solved and the resulting update applied according to \eqref{abstract parameter update}. In practice, however, we observe only very limited success with this strategy. The main difficulty is that \eqref{discrete newton system} arises from a discretized saddle point problem. Although the continuous formulation \eqref{Newton variational equation} satisfies the inf-sup condition \eqref{eq:inf-sup condition}, this stability property does not automatically carry over to the discrete problem \eqref{Newton discrete problem}, since it need not be inherited by the discrete tangent spaces.  Moreover, $\mathrm{G}^{\mathrm{N}}(\xi)$ is severely ill-conditioned both due to non-injectivity of $D\mathcal{P}(\xi)$ and the properties of $DR(w_{\xi})$; see also \cite{RyckBMB24}. Consequently, stabilization is required when solving \eqref{discrete newton system}. Since $\mathrm{G}^{\mathrm{N}}(\xi_k)$ is indefinite, standard techniques, such as Tikhonov regularization, are not directly applicable. Although \eqref{discrete newton system} can be solved using a pseudo-inverse, for instance, we observe in this case strong sensitivity to the initialization of $\xi$ and poor behavior of the iterates, which becomes more pronounced as the network size increases.

One way to address these difficulties is to apply $DR(w_k)^\ast$ to \eqref{Newton update} before discretization,
yielding the normal equation
\begin{align}\label{eq:normal eq}
DR(w_k)^\ast DR(w_k)d_k=-DR(w_k)^\ast R(w_k).
\end{align}
This is the first-order optimality condition for the linearized
least-squares problem underlying the Gauss--Newton approach,
which we discuss in the next subsection.
Although the resulting operator is positive definite,
forming normal equations squares the condition number.
In particular, $C(p)C(p)^\ast=\alpha^{-1}B\chi_{\mathcal I_p}B^\ast$ in
\eqref{saddle point op} enters quadratically in
\eqref{eq:normal eq}, amplifying its unfavorable scaling
as $\alpha\downarrow0$.
We therefore first exploit the block structure of \eqref{Newton variational equation} to derive an alternative solution strategy for Newton's method based on a Schur-complement reduction. For this purpose, we again adopt a function space perspective. 

The saddle-point problem \eqref{Newton variational equation} can be written componentwise as:
\begin{equation}\label{component}
\begin{aligned}
M^\ast M \delta y_{k} + A^\ast \delta p_{k} &= -R_{1}(w_{k}), \quad \text{in} \ \  Y^{\ast}, \\
A\delta y_{k} - C(p_k)C(p_k)^{\ast} \delta p_{k} &= - R_{2}(w_{k}), \quad \text{in} \ \  P^{\ast}.
\end{aligned}
\end{equation}
Formally solving the first equation for $\delta y_{k}$ yields
\begin{align}\label{exp for delta y}
\delta y_{k} = - (M^{\ast}M)^{-1} (R_{1}(w_{k}) + A^\ast  \delta p_{k} ).
\end{align}
Plugging \eqref{exp for delta y} into the second equation in \eqref{component} yields
\begin{align}\label{Schur complement}
[A(M^{\ast}M)^{-1}A^\ast + C(p_k) C(p_k)^{\ast}]\delta p_{k} = R_{2}(w_{k}) - A(M^{\ast}M)^{-1} \, R_{1}(w_{k}).  
\end{align}
The operator in the square brackets is the so-called Schur complement of \eqref{component}. According to the Schur complement approach, determining an update direction 
$d_{k}$ requires first solving \eqref{Schur complement} for $\delta p_{k}$, and subsequently recovering $\delta y_{k}$ from the second equation.  However, $M^{\ast}M$ is not surjective in general. Therefore, the existence of $(M^{\ast}M)^{-1}$ in the above expressions is not guaranteed, nor is it required within an appropriate functional-analytic framework. Here, we follow the construction of the Schur complement proposed in \cite{schiela2014operator} (see also \cite{ulbrich2015preconditioners}), with the necessary adaptations to make it amenable to neural network–based discretization. For the remainder of the section we assume that the range of $M$ is dense in $H$.

We now cast \eqref{Schur complement} into a variational form. Since $M^{\ast} : H \rightarrow Y^{\ast}$ is injective owing to the density of $\mathrm{ran}\,M$ in $H$, its corestriction $M^\ast : H \rightarrow \mathrm{ran}(M^\ast)$ is bijective. We equip $\operatorname{ran}M^\ast$ with the inner product
\begin{align}\label{SN: M-inner-product}
    \langle v,z\rangle_{M^\ast}
    \coloneqq
    \langle M^{-\ast}v,M^{-\ast}z\rangle_H,
    \qquad
    v,z\in\operatorname{ran}M^\ast.
\end{align}
Since $M^\ast:H\to\operatorname{ran}M^\ast$ is an isometric isomorphism and $H$ is a Hilbert space, $(\operatorname{ran}M^\ast,\|\cdot\|_{M^\ast})$ is also a Hilbert space, where $\|\cdot\|_{M^\ast}$ denotes the norm induced by \eqref{SN: M-inner-product}. Let
\begin{align}
\widehat{Y}: = (\operatorname{ran} \, M^\ast, \lVert \, \cdot \,\rVert_{M^{\ast}})^{\ast},
\end{align}
so that $\widehat{Y}^{\ast} = (\mathrm{ran} \, M^\ast, \lVert \, \cdot \,\rVert_{M^{\ast}})$ by reflexivity. We denote the corestriction of $M^{\ast}$ to $\widehat{Y}^{\ast}$ by $\widehat{M}^{\ast} : H \rightarrow \widehat{Y}^{\ast}$, and its adjoint by $\widehat{M} : \widehat{Y} \rightarrow H$. Since $\widehat{M}^{\ast}$ is bijective, so is $\widehat{M}$. For $y \in Y$, we define the Schur domain
\begin{align}
D_{K}: = A^{-\ast}( \textrm{ran} \, M^{\ast}) = \{ p \in P: A^{\ast} p \in \widehat{Y}^{\ast} \}\subset P,
\end{align}
on which the following bilinear form is defined:
\begin{align}\label{form K}
\langle q, z \rangle_{K}: = \langle A^\ast q, A^\ast z \rangle_{M^{\ast}} + \langle C(p_k)^{\ast} q, C(p_k)^{\ast} z \rangle_{U}, \qquad q, z \in D_{K}. 
\end{align}
For every $q\in D_K$, we have
\begin{align}
\langle q,q\rangle_K = \|M^{-\ast}A^\ast q\|_H^2 + \|C(p_k)^\ast q\|_U^2 \geq \|M^{-\ast}A^\ast q\|_H^2.
\end{align}
Since $A^\ast q\in \operatorname{ran}M^\ast$, it follows that $ A^\ast q = M^\ast M^{-\ast}A^\ast q$. Hence, we get
\begin{align}
\|A^\ast q\|_{Y^\ast} \leq \|M^\ast\|_{\mathcal L(H,Y^\ast)} \|M^{-\ast}A^\ast q\|_H.
\end{align}
Moreover, since $A^\ast:P\to Y^\ast$ is an isomorphism,
\begin{align}
    \|q\|_P
    \leq
    \|A^{-\ast}\|_{\mathcal L(Y^\ast,P)}
    \|A^\ast q\|_{Y^\ast}.
\end{align}
Combining the preceding estimates yields 
\begin{align}\label{eq:K-coercivity}
\langle q,q\rangle_K \geq
\frac{1}{
\|A^{-\ast}\|_{\mathcal L(Y^\ast,P)}^2
\|M^\ast\|_{\mathcal L(H,Y^\ast)}^2
}
\|q\|_P^2,
\qquad
\forall{q}\in D_K.
\end{align}
Therefore, coercivity of $\langle\cdot,\cdot\rangle_K$ follows from the well-posedness of the state equation and the continuity of $M^\ast$.  In fact, $D_{K}$ is complete with respect to the induced norm $\lVert \, \cdot \,\rVert_{K}$; cf. \cite{ulbrich2015preconditioners}. Thus, $D_{K}$ is a Hilbert space. 

The inner product \eqref{form K} is nothing but the weak form of the Schur complement operator in \eqref{Schur complement}. Thus, we find $\delta p_k \in D_{K}$ by solving the variational equation 
\begin{align}\label{eq for p}
\langle \delta p_k, v \rangle_{K} =   \langle R_{2}(w_k), v \rangle_{P^\ast, P} - \langle R_{1}(w_k), A^{\ast} v \rangle_{\widehat{Y}^{\ast}}, \quad \forall{v} \in D_{K}.
\end{align}
Since $R_{1}(w_k) \in \widehat{Y}^{\ast}$ for $p_k \in D_{K}$, its well-posedness follows from the Riesz representation theorem. 

Upon determination of $\delta p_k$, we recover $\delta y_k$ from
the second equation in \eqref{component},
\begin{align}\label{eq:state-recovery-strong}
A\delta y_k = C(p_k)C(p_k)^{\ast}\delta p-R_2(w_k).
\end{align}
Discretizing its weak formulation using independent state
and adjoint tangent spaces leads to a Petrov--Galerkin
projection.
Since the corresponding discrete inf--sup condition is not
guaranteed for a generic pair of neural network ansatzes,
we instead employ a least-squares formulation. Assume that $H$ is continuously embedded in $P^{\ast}$ and
that $C(p_k)C(p_k)^{\ast}\delta p-R_2(w_k)\in H$. We introduce
\begin{align}\label{eq:state-recovery-domain}
D_A:=\{v\in Y:Av\in H\}, \qquad
\lVert v\rVert_{D_A}:=\lVert Av\rVert_H.
\end{align}
Since $A:Y\to P^{\ast}$ is an isomorphism,
$A:D_A\to H$ is an isometric isomorphism, and $D_A$ is a
Hilbert space. We determine $\delta y_k$ by
\begin{align}\label{eq:state-recovery-ls}
\delta y_k
=\underset{v\in D_A}{\arg\min}\;
\frac{1}{2}\lVert Av-C(p_k)C(p_k)^{\ast}\delta p_k + R_2(w_k)\rVert_H^2.
\end{align}
The normal equation in its variational formulation reads: Find $\delta y_k\in D_A$ such that
\begin{align}\label{eq for y}
\langle A\delta y_k,Av\rangle_H
=\langle C(p_k)C(p_k)^{\ast}\delta p-R_2(w_k),Av\rangle_H,
\qquad \forall v\in D_A.
\end{align}
The bilinear form on the left-hand side is continuous
and coercive in the norm \eqref{eq:state-recovery-domain},
while the right-hand side is bounded.
Thus, \eqref{eq for y} admits a unique solution by the
Riesz representation theorem.

Hereafter, we proceed with the neural-network--based discretization. Galerkin-projecting \eqref{eq for p} onto the tangent space $T_{\psi_{k}} \mathcal{M}$ yields 
\begin{align}\label{discrete schur complement}
\mathrm{G}^{K}(\psi_{k}) \delta \psi_{k} = \mathrm{d}p_{\psi_{k}}^\ast R_{2}(w_{\xi_{k}}) - (M^{-\ast}A^\ast \, \mathrm{d}p_{\psi_k})^\ast M^{-\ast}R_{1}(w_{\xi_k}),
\end{align} 
where the Schur Gramian matrix $\mathrm{G}^{K}(\psi)\in \mathbb{R}^{N_{p} \times N_{p}}$ is defined by
\begin{align*}
\mathrm{G}^{K}(\psi)_{ij}=  \left\langle
        \partial_{\psi_j}p_{\psi},
        \partial_{\psi_i}p_{\psi}
    \right\rangle_{K}.
\end{align*}
Since \eqref{form K} is coercive, $\mathrm{G}^{K}(\psi)$ is positive semidefinite, and the system  \eqref{discrete schur complement} is uniquely solvable for $\delta \psi_{k}$ after Tikhonov regularization.  The corresponding function space update is then given by
\begin{align*}
\delta p_{\psi_{k}} = \sum_{i=1}^{N_{p}} (\delta \psi_{k})_{i} \, \partial_{\psi_{i}} p_{\psi_{k}}.
\end{align*}
Substituting this expression into \eqref{eq for y} and discretizing $\delta y_k$ in $T_{\theta_k}\mathcal M$ yields
\begin{align}\label{discrete state recovery}
\begin{split}
\mathrm{G}^{A}(\theta_k)\delta\theta_k
={}&-(A\,\mathrm{d}y_{\theta_k})^{\ast}R_2(w_{\xi_k})+(A\,\mathrm{d}y_{\theta_k})^{\ast}
C(p_{\psi})C(p_{\psi})^{\ast}\mathrm{d}p_{\psi_k}\,\delta\psi_k.
\end{split}
\end{align}
The matrix on the left-hand side is the Gramian
\begin{align}\label{state recovery Gramian}
\begin{split}
\mathrm{G}^{A}(\theta_k)&:=(A\,\mathrm{d}y_{\theta_k})^{\ast}
(A\,\mathrm{d}y_{\theta_k}), \qquad
\mathrm{G}^{A}(\theta_k)_{ij}
=\left\langle A\partial_{\theta_j}y_{\theta_k},
A\partial_{\theta_i}y_{\theta_k}\right\rangle_H.
\end{split}
\end{align}
Thus, \eqref{discrete state recovery} is uniquely solvable for $\delta\theta_k$ after Tikhonov regularization. Solving this system defines the corresponding parameter update \eqref{abstract parameter update}.


\subsubsection{Semismooth Gauss--Newton method}
Starting from the energy \eqref{PINN energy}, the Gauss--Newton method linearizes the residual at each iterate $w_k$, employing the Newton derivative of the projection. The update direction $d_k$ is computed as the minimizer of the resulting linear least-squares problem, i.e.,
\begin{align}\label{GN direction}
d_k
=
\underset{d\in W}{\arg\min}\;
\frac{1}{2}\bigl\lVert R(w_k)+DR(w_k)\,d \bigr\rVert_{\mathcal Q}^{2},
\end{align}
where $\lVert\cdot\rVert_{\mathcal Q}$ is chosen to be compatible with the regularity of the linearized equations while remaining computationally tractable at the discrete level.

The first-order optimality conditions (normal equations) of \eqref{GN direction} for computing $d_k\in W$ 
are
\begin{equation}\label{variational GN equation}
\mathcal{A}^{\mathrm{GN}}[w_k](d_k, v)
=
-\langle R(w_k),\, DR(w_k)v \rangle_{\mathcal Q},
\qquad \forall v\in W,
\end{equation}
where the bilinear form $\mathcal{A}^{\mathrm{GN}}[w_k]\colon W\times W\to\mathbb{R}$ is given by
\begin{equation}\label{GN form}
\mathcal{A}^{\mathrm{GN}}[w_k](d,v)
=
\langle DR(w_k)d,\, DR(w_k)v \rangle_{\mathcal Q}.
\end{equation}
By construction, this bilinear form 
is symmetric and positive semidefinite. Coercivity, and hence well-posedness of \eqref{variational GN equation}, does not follow from the abstract setting alone. Rather it has to be established on a case-by-case basis in a concrete application; typically, however, the form is indeed coercive.

Using the block structure \eqref{saddle point op} of $DR(w_k)$ and the product structure $\mathcal Q = \mathcal Q_1\times\mathcal Q_2$, 
the bilinear form becomes
\begin{align*}
\mathcal{A}^{\mathrm{GN}}[w_k](v,w)
=
\begin{pmatrix}
w_1 \\ w_2
\end{pmatrix}^{\!\top}
\begin{pmatrix}
T_1 & T_2(p_{k}) \\
T_2(p_{k})^\ast & T_3(p_{k})
\end{pmatrix}
\begin{pmatrix}
v_1 \\ v_2
\end{pmatrix},
\end{align*}
with the following components:
\begin{equation}\label{GN components}
\begin{aligned}
\langle T_1 v_1,w_1\rangle_{Y^\ast,Y}
&=
\langle M^\ast M v_1,\, M^\ast M w_1\rangle_{\mathcal{Q}_1}
+
\langle Av_1,\, Aw_1\rangle_{\mathcal{Q}_2},
\\[0.3em]
\langle T_2(p_k)v_2,w_1\rangle_{Y^\ast,Y}
&=
\langle A^\ast v_2,\, M^\ast M w_1\rangle_{\mathcal{Q}_1}
-
\langle C(p_k)C(p_k)^\ast v_2,\, Aw_1\rangle_{\mathcal{Q}_2},
\\[0.3em]
\langle T_3(p_k)v_2,w_2\rangle_{P^\ast,P}
&=
\langle A^\ast v_2,\, A^\ast w_2\rangle_{\mathcal{Q}_1}
+
\langle C(p_k)C(p_k)^\ast v_2,\,
C(p_k)C(p_k)^\ast w_2\rangle_{\mathcal{Q}_2}.
\end{aligned}
\end{equation}

For the neural network discretization, we perform a Galerkin projection of \eqref{variational GN equation} onto the tangent space $T_{\xi_k}\mathcal M$. Thus, we seek $d_{\xi_k}\in T_{\xi_k}\mathcal M$ such that
\begin{align}\label{GN discrete problem}
\mathcal{A}^{\mathrm{GN}}[w_{\xi_k}](d_{\xi_k},\, v_{\xi_k})
=
-\langle R(w_{\xi_k}),\, DR(w_{\xi_k})\, v_{\xi_k} \rangle_{\mathcal Q}, \qquad  \forall{v_{\xi_k}}\in T_{\xi_k}\mathcal M.
\end{align}
Expanding $d_{\xi_k}$ in the spanning directions $(\partial_{\theta_i}y_{\theta_k},0)$, $i=1,\ldots,N_y$, and $(0,\partial_{\psi_j}p_{\psi_k})$, $j=1,\ldots,N_p$, and testing against the same directions yields the linear system
\begin{align}\label{GN system}
\mathrm{G}^{\mathrm{GN}}(\xi_k)\,\delta\xi_k
=
-\nabla \mathcal{L}(\xi_k),
\qquad
\delta\xi_k = \begin{bmatrix} \delta\theta_k \\ \delta\psi_k \end{bmatrix},
\end{align}
where the right-hand side is given by \eqref{first-order gradient}, and the Gauss--Newton matrix has the block structure
\begin{align}\label{GN matrix blocks}
\mathrm{G}^{\mathrm{GN}}(\xi_k)
=
\begin{bmatrix}
\mathrm{G}_{yy}(\theta_k) & \mathrm{G}_{yp}(\theta_k, \psi_k) \\[0.2em]
\mathrm{G}_{yp}(\theta_k, \psi_k)^\top & \mathrm{G}_{pp}(\psi_k)
\end{bmatrix}
\in \mathbb{R}^{N\times N},
\end{align}
where $\mathrm{G}_{yy}(\theta_k)\in\mathbb{R}^{N_y\times N_y}$,
$\mathrm{G}_{yp}(\theta_k, \psi_k)\in\mathbb{R}^{N_y\times N_p}$,
and $\mathrm{G}_{pp}(\psi_k)\in\mathbb{R}^{N_p\times N_p}$
have entries
\begin{equation*}
\begin{aligned}
(\mathrm{G}_{yy}(\theta_k))_{ij}
=
\langle T_1\partial_{\theta_j}y_{\theta_k}
\partial_{\theta_i}y_{\theta_k}\rangle_{Y^\ast,Y},
\ 
&(\mathrm{G}_{yp}(\theta_k, \psi_k))_{ij}
=
\langle T_2(p_{\psi_k})\partial_{\psi_j}p_{\psi_k},\,
\partial_{\theta_i}y_{\theta_k}\rangle_{Y^\ast,Y},
\\[0.3em]
(\mathrm{G}_{pp}(\psi_k))_{ij}
&=
\langle T_3(p_{\psi_k})\partial_{\psi_j}p_{\psi_k}
\partial_{\psi_i}p_{\psi_k}\rangle_{P^\ast,P}.
\end{aligned}
\end{equation*}
As a Gramian of the tangent vectors with respect to the semidefinite form \eqref{GN form}, the matrix $\mathrm{G}^{\mathrm{GN}}(\xi_k)$ is symmetric positive semidefinite, so that \eqref{GN system} is amenable to Tikhonov regularization and direct solution methods. Solving \eqref{GN system} after a suitable quadrature approximation then yields the update \eqref{abstract parameter update}.

\section{Numerical solver design}\label{sec:solver-design}
By default, we employ smooth feedforward networks of the form
\begin{align}\label{solver:ansatz}
y_\theta(x)=l(x)\,\mathrm{NN}_\theta(\Phi_y(x))+g_y(x),
\qquad
p_\psi(x)=l(x)\,\mathrm{NN}_\psi(\Phi_p(x)),
\end{align}
where $l: \Omega \rightarrow \mathbb{R}$ is the so-called smooth hard-constraint function with $\restr{l}{\partial\Omega}=0$ and $l>0$ in $\Omega$, while $g_y$ is a fixed lift of the prescribed state boundary data \cite{berg2018unified, sukumar2022exact}. For homogeneous data, $g_y\equiv0$. To facilitate the approximation of high-frequency components, we optionally introduce Fourier feature embeddings \cite{wang2021eigenvector}:
\begin{align}\label{solver:fourier}
\Phi(x)
=
\begin{bmatrix}
\sin(2\pi B_{ff}x)^\top & \cos(2\pi B_{ff}x)^\top
\end{bmatrix}^{\top},
\qquad
B_{ff}\in\mathbb R^{m_{FF}\times d},
\end{align}
with fixed frequency matrices, which may be chosen
independently for $\Phi_y$ and $\Phi_p$; otherwise,
$\Phi_y=\Phi_p=\mathrm{id}$.
The control is recovered through
\eqref{control formula}.

For the $L^2$ residual inner products, we realize \eqref{GN system} by applying quadrature to \eqref{GN matrix blocks}. The resulting factorization uses the collocated differentials \eqref{eq:collocated_diff} and the residual Jacobian
\begin{align}\label{solver:residual-jacobian}
\mathrm J_R(\xi)
:=
\begin{bmatrix}
\mathrm{ev}_S\circ D_yR_1(w_\xi)\,\mathrm{d}y_\theta &
\mathrm{ev}_S\circ D_pR_1(w_\xi)\,\mathrm{d}p_\psi \\
\mathrm{ev}_S\circ D_yR_2(w_\xi)\,\mathrm{d}y_\theta &
\mathrm{ev}_S\circ D_pR_2(w_\xi)\,\mathrm{d}p_\psi
\end{bmatrix}
\in\mathbb R^{2S\times N}.
\end{align}
For the block form \eqref{saddle point op}, these blocks are
$\mathrm J_{M^\ast My}$, $\mathrm J_{A^\ast p}$,
$\mathrm J_{Ay}$, and $-\mathrm J_{C(p_{\psi_k})C(p_{\psi_k})^\ast p}$, respectively. Collecting the quadrature weights in $\mathcal{W} =\operatorname{diag}( \mathcal{W}_1,\mathcal{W}_2)$, we obtain
\begin{align}\label{solver:gramian}
\widehat{\mathrm G}^{\mathrm{GN}}(\xi)
=\mathrm J_R(\xi)^\top\mathcal{W}\,\mathrm J_R(\xi),
\qquad
\nabla\widehat{\mathcal L}(\xi)
=\mathrm J_R(\xi)^\top\mathcal{W}\,\mathrm R(\xi).
\end{align}
Parameter redundancies may cause rank deficiency, so we solve the regularized system
\begin{align}\label{solver:gn-system}
\bigl(\widehat{\mathrm G}^{\mathrm{GN}}(\xi_k)+\mu_k\mathrm I_N\bigr)\delta\xi_k
=-\mathrm J_{R,k}^{\top}\mathcal{W}_k\,\mathrm R_k,
\qquad \text{with }\mu_k>0,
\end{align}
by Cholesky factorization and triangular solves. Here,
$\mathrm J_{R,k}=\mathrm J_R(\xi_k)$ and $\mathrm R_k=\mathrm R(\xi_k)$,
with the current collocation set understood.

For large neural networks, the parameter-space Cholesky factorization may dominate the computational cost. Since $\operatorname{rank}(\widehat{\mathrm G}^{\mathrm{GN}})\leq\min\{2S,N\}$, for $2S  \ll N$ we may exploit the residual-space formulations using the Woodbury identity \cite{guzman2026improving}:
\begin{align}\label{solver:woodbury}
(\mathrm J_R^\top\mathcal{W}\,\mathrm J_R+\mu\mathrm I_N)^{-1}
\mathrm J_R^\top\mathcal{W}
=
\mathrm J_R^\top
(\mathrm J_R\mathrm J_R^\top+\mu\mathcal{W}^{-1})^{-1}.
\end{align}
Consequently, \eqref{solver:gn-system} can be solved equivalently by
\begin{align}\label{solver:dual-step}
(\mathrm J_{R,k}\mathrm J_{R,k}^\top+\mu_k\mathcal{W}_k^{-1})z_k
=\mathrm R_k,
\qquad
\delta\xi_k=-\mathrm J_{R,k}^\top z_k.
\end{align}
This replaces an $N\times N$ factorization by an $2S \times 2S$ factorization without changing the regularized direction or forming the parameter-space Gramian. Excluding Jacobian evaluation, the dense algebra then costs $\mathcal O(S^2N+S^3)$ rather than $\mathcal O(SN^2+N^3)$.

If the collocation point set is itself large, the solve in \eqref{solver:dual-step} can become expensive. To reduce the costs, we employ mini-batches $\mathcal B_k=\{x_i^{(k)}\}_{i=1}^{b_\Omega}\subset\Omega$ consisting of $b_\Omega\ll S$ collocation points sampled independently and uniformly at each iteration. The sample-space system then has dimension $2b_\Omega \times 2b_\Omega$ with $2b_\Omega\ll 2S$, accounting for the two residual components. However, each batch captures curvature only partially, motivating the incorporation of information from previous iterations. To achieve this, the so-called SPRING formulation \cite{goldshlager2024kaczmarz, guzman2026improving} replaces the zero-centred Tikhonov term by
$\frac{\mu_k}{2}\lVert s-\beta s_{k-1}\rVert_2^2$
in the linearized least-squares problem, where $0\leq\beta<1$.
Starting from $s_{-1}=0$, at each iteration $k\geq0$ we draw fresh batches and assemble $\mathrm R_k$, $\mathrm J_{R,k}$, and $\mathcal{W}_k$ at $\xi_k$. Here, $\mathcal{W}_k=(|\Omega|/b_\Omega)\mathrm I_{2b_\Omega}$ contains the respective Monte Carlo quadrature weights.
The shifted system and the bias-corrected direction are
\begin{align}\label{solver:spring}
(\mathrm J_{R,k}\mathrm J_{R,k}^\top+\mu_k \mathcal{W}_k^{-1})z_k
=\mathrm R_k+\beta\mathrm J_{R,k}s_{k-1}, \qquad s_k
=\frac{\beta s_{k-1}-\mathrm J_{R,k}^\top z_k}
{\sqrt{1-\beta^{2(k+1)}}}.
\notag
\end{align}
We set $\delta\xi_k=s_k$ in \eqref{abstract parameter update} and retain $s_k$, rather than $\eta_ks_k$, for the next iteration. Setting $\beta=0$ and using the full collocation set recovers the regularized Gauss--Newton method \eqref{solver:dual-step}. In the latter case, we determine the step size $\eta_k$ in \eqref{abstract parameter update} by Armijo backtracking, choosing the first $\eta_k\in\{1,\rho,\rho^2,\ldots\}$, $0<\rho<1$, satisfying
\begin{align}\label{solver:armijo}
\widehat{\mathcal L}(\xi_k+\eta_k\delta\xi_k)
\leq
\widehat{\mathcal L}(\xi_k)
+c\eta_k\,\nabla\widehat{\mathcal L}(\xi_k)^\top\delta\xi_k,
\qquad 0<c<1.
\end{align}
The same procedure is applied to Newton--Schur, as well. The collocation points and quadrature weights are kept fixed throughout each line search. Finally we mention that the line search in \eqref{solver:armijo} can be rigorously analyzed when $U_{\text{ad}}=U$, since then the projection in $R_2$ becomes the identity and $\widehat{\mathcal{L}}$ is smooth; otherwise the presence of $\mathcal{P}_{U_{\text{ad}}}$ renders $\widehat{\mathcal L}$ nonsmooth and  $\eqref{solver:armijo}$ a heuristic only, which worked however well in our computational practice.


\section{Applications to optimal control problems with elliptic PDEs}\label{sec:numerical_tests}
In this section, we evaluate the proposed optimization algorithms on PDE-constrained optimization problems governed by elliptic equations with control and state constraints.  These problems share the following functional setting: $U = H = L^{2}(\Omega)$ and $Y := P := H^{1}_{0}(\Omega)$. For the Gelfand triple $H^{1}_{0}(\Omega) \hookrightarrow L^{2}(\Omega) \hookrightarrow H^{-1}(\Omega)$, the continuous embedding $\mathcal{E}: H^{1}_{0}(\Omega) \rightarrow L^{2}(\Omega)$ is injective and has dense range, which implies that its adjoint $\mathcal{E}^{\ast}: L^{2}(\Omega) \rightarrow H^{-1}(\Omega)$ has dense range and injective as well.

\subsection{Optimal control with control constraints} We consider the following optimal control problem 
\begin{align}\label{elliptic OCP}
& \underset{(y,u) \in Y\times U_{\text{ad}}}{\min} \ J(y,u):=  \frac{1}{2}\lVert M y - y_{d} \rVert_{L^{2}(\Omega)}^{2} + \frac{\alpha}{2}\lVert u\rVert_{L^{2}(\Omega)}^{2} \ \   \text{s.t.} \ \ Ay - Bu = f, 
\end{align}
where $A=-\Delta$ is the strong form of the Laplacian $A:D_A\to L^2(\Omega)$, with $D_A=H^2(\Omega)\cap H_0^1(\Omega)\subset Y$, under the assumed elliptic regularity and with $f\in L^2(\Omega)$. Such a regularity assumption guarantees that $R_{2}(w) \in L^{2}(\Omega)$. Furthermore, $M: Y \rightarrow H$ is the embedding $\mathcal{E}$, and $B: U \rightarrow P^{\ast}$ is given by
\begin{align}\label{B operator}
\langle Bu, v \rangle_{P^{\ast}, P} = \int_{\Omega} u \, \mathcal{E} v \, dx =  \langle \mathcal{E}^{\ast}u,  v \rangle_{P^{\ast}, P}. 
\end{align}
For the set of admissible controls with bilateral control constraints $U_{\text{ad}}: = \{u  \in  L^{2}(\Omega):  \ u_{a} \leq u \leq  u_{b} \}$, where $u_{a}<u_{b}$ almost everywhere. We introduce the discrete matrices common to the proposed approaches. The matrices $\mathrm J_y(\theta),\mathrm J_{\Delta y}(\theta)\in\mathbb R^{S\times N_y}$
and $\mathrm J_p(\psi),\mathrm J_{\Delta p}(\psi),
\mathrm J_{\chi_{\mathcal I_{p_\psi}}p}(\psi)\in\mathbb R^{S\times N_p}$
are given by
\begin{gather}\label{CC jacobians}
(\mathrm J_{\Delta y})_{ij}
=\partial_{\theta_j}\Delta y_\theta(x^{(i)}),\quad
(\mathrm J_{\Delta p})_{ij}
=\partial_{\psi_j}\Delta p_\psi(x^{(i)}),\quad
(\mathrm J_y)_{ij}
=\partial_{\theta_j}y_\theta(x^{(i)})
\notag\\
(\mathrm J_p)_{ij}
=\partial_{\psi_j}p_\psi(x^{(i)}),\quad
(\mathrm J_{\chi_{\mathcal I_{p_\psi}}p})_{ij}
=\chi_{\mathcal I_{p_\psi}}(x^{(i)})\partial_{\psi_j}p_\psi(x^{(i)}),
\end{gather}
where $\{x^{(i)}\}_{i=1}^{S}\subset\Omega$ are the Monte Carlo samples.

For the Schur complement approach, we note that $\widehat{Y}^{\ast} = \mathrm{ran} \, M^{\ast}$ can be identified with $L^{2}(\Omega)$ as a subset of $H^{-1}(\Omega)$, thus $\lVert \, \cdot \, \rVert_{M^{\ast}} = \lVert  M^{-\ast} \cdot \rVert_{H} = \lVert \, \cdot \,\rVert_{L^{2}(\Omega)}$, and $\widehat{Y} = L^{2}(\Omega)$ with $\widehat{M} = id_{L^{2}(\Omega)}$. The following domain is then used for the adjoint problem 
\begin{align}
D_{K} = \{ p \in P: \exists f \in L^{2}(\Omega) : \langle A^{\ast} p, v \rangle_{P^{\ast}, P} = \int_{\Omega} f v \, dx \quad \forall{v} \in H^{1}_{0}(\Omega) \}. 
\end{align}
Thus, $ A^{\ast} : D_{K} \rightarrow \widehat{Y} $ is the strong form of the Laplacian, with $ D_{K} \subset H^{2}(\Omega) \cap H^{1}_{0}(\Omega) $. Moreover, if $ \Omega $ is sufficiently regular, then $ D_{K}$ coincides with $H^{2}(\Omega) \cap H^{1}_{0}(\Omega)$. Note that the strong form of $-\Delta$ for the adjoint equation and the respective condition $R_{1}(w) \in L^{2}(\Omega)$ appear naturally, whereas the possibility of expressing the state equation in strong form depends on the regularity properties of $f$ and $\Omega$.

According to \eqref{form K}, we get
\begin{align}
\langle v, z \rangle_{K}   =  \int_{\Omega} \Delta v \, \Delta z \, dx +   \alpha^{-1}\int_{\Omega}\chi_{\mathcal I} \, v \, \chi_{\mathcal{I}}z \, dx.
\end{align}
Upon discretization using quadratures, we obtain the linear system
\begin{align}\label{elliptic Schur system}
\widehat{\mathrm{G}}^{K}(\xi_k)\delta\psi_k
&=\widehat{\mathrm g}_{p}(\xi_k),
\end{align}
where the empirical Gramian and the right-hand side are given by
\begin{align}
\widehat{\mathrm G}^{K}(\xi_k)
=\mathrm J_{\Delta p}^{\top}\mathcal W\,\mathrm J_{\Delta p}
+\alpha^{-1}\mathrm J_p^{\top}\mathcal W\,\mathrm J_{\chi_{\mathcal I}p}, \qquad \widehat{\mathrm g}_{p}(\xi_k)
=\mathrm J_p^{\top}\mathcal W\,\mathrm R_2
+\mathrm J_{\Delta p}^{\top}\mathcal W\,\mathrm R_1.
\notag
\end{align}
For the state recovery, problem \eqref{eq for y} reads: find
$\delta y \in D_A$ such that
\begin{align}\label{elliptic state recovery}
    \langle \Delta \delta y, \Delta v \rangle_{L^2(\Omega)}
    =
    \left\langle
        R_2(w) - \alpha^{-1}\chi_{\mathcal I_{p_k}}\delta p,
        \Delta v
    \right\rangle_{L^2(\Omega)},
    \qquad
    \forall v \in D_A.
\end{align}
Upon discretization using the same quadrature rule, we obtain
\begin{align}\label{elliptic discrete state recovery}
    \widehat{\mathrm G}^{A}(\theta_k)\,\delta\theta_k
    =
    \widehat{\mathrm g}_{y}(\xi_k,\delta\psi_k),
\end{align}
where 
\begin{align*}
\widehat{\mathrm G}^{A}(\theta_k)
=\mathrm J_{\Delta y}^{\top}\mathcal W \mathrm J_{\Delta y}, \quad \widehat{\mathrm g}_{y}(\xi_k,\delta\psi_k)= \mathrm J_{\Delta y}^{\top} \mathcal W \left( \mathrm R_2 - \alpha^{-1} \mathrm J_{\chi_{\mathcal I_{p_{k}}}p}\, \delta\psi_k \right).
\end{align*}
Both \eqref{elliptic Schur system} and
\eqref{elliptic discrete state recovery} are solved with Tikhonov
regularization. The resulting directions are then combined as
$\delta\xi_k = (\delta\theta_k,\delta\psi_k)$ and applied according to
\eqref{abstract parameter update}.

For the Gauss--Newton method, we choose
$\mathcal Q_1=\mathcal Q_2=L^2(\Omega)$ and pose
\eqref{GN direction}--\eqref{variational GN equation} on
$D_A\times D_K$ in place of $W$, equipped with the product norm
\begin{align}\label{eq:elliptic-product-norm}
\lVert (v,q)\rVert_{D_A\times D_K}^2
:=
\lVert v\rVert_{H^2(\Omega)}^2
+
\lVert q\rVert_{H^2(\Omega)}^2.
\end{align}
Here, $A=A^\ast=-\Delta$ and
$C(p_k)C(p_k)^\ast q=\alpha^{-1}\chi_{\mathcal I p_k}q$ yield the bilinear form
\begin{align}\label{eq:elliptic-GN-form}
\begin{split}
\mathcal A^{\mathrm{GN}}[w_k]
\bigl((v,q),(\bar v,\bar q)\bigr)
={}&
\left\langle
v+Aq,\,
\bar v+A\bar q
\right\rangle_{L^2(\Omega)}
\\
&+
\left\langle
Av-\alpha^{-1}\chi_{\mathcal Ip_k}q,\,
A\bar v-\alpha^{-1}\chi_{\mathcal I_{p_k}}\bar q
\right\rangle_{L^2(\Omega)}.
\end{split}
\end{align}

\begin{lemma}\label{lem:elliptic-GN-coercivity}
For $\alpha>0$, the bilinear form
\eqref{eq:elliptic-GN-form} is continuous on
$D_A\times D_K$ with respect to the norm
\eqref{eq:elliptic-product-norm}. In addition, it is coercive in the sense that
\begin{align}\label{eq:elliptic-GN-coercivity}
\mathcal A^{\mathrm{GN}}[w_k]\bigl((v,q),(v,q)\bigr)
\geq
\frac{c\,\alpha}{1+\alpha}
\lVert (v,q)\rVert_{D_A\times D_K}^2, \qquad \forall{(v,q)} \in D_A\times D_K,
\end{align}
where $c>0$ is independent of $\alpha$ and $\mathcal I_{p_k}$.
\end{lemma}

\begin{proof}
Continuity follows from the boundedness of
$A:H^2(\Omega)\cap H_0^1(\Omega)\to L^2(\Omega)$ and
$0\leq\chi_{\mathcal I_{p_{k}}}\leq1$.
For $(v,q)\in D_A\times D_K$ with $v,q \neq 0$, set $r=(r_1,r_2)$ with
$r_1=v+Aq$ and $r_2=Av-\alpha^{-1}\chi_{\mathcal I_{p_k}}q$.
Self-adjointness of $A$ and idempotence $\chi_{\mathcal I_{p_{k}}}^2 = \chi_{\mathcal I_{p_{k}}}$
yield
\begin{align*}
\langle r_1,Aq\rangle_{L^2(\Omega)}
 -\langle r_2,q\rangle_{L^2(\Omega)}=\lVert Aq\rVert_{L^2(\Omega)}^2
+\alpha^{-1}\lVert\chi_{\mathcal I_{p_{k}}}q\rVert_{L^2(\Omega)}^2 =: \mathrm{S}^{2}.
\end{align*}
Observe that $\mathrm{S} \neq 0$. The Cauchy--Schwarz  and 
$\lVert q\rVert_{L^2(\Omega)}\leq C_{\Omega}\lVert Aq\rVert_{L^2(\Omega)}$
 imply
\begin{align*}
\mathrm{S}^{2}
&\leq
\lVert r_1\rVert_{L^2(\Omega)}\lVert Aq\rVert_{L^2(\Omega)}
+\lVert r_2\rVert_{L^2(\Omega)}\lVert q\rVert_{L^2(\Omega)}
\\
& \leq
\bigl(\lVert r_1\rVert_{L^2(\Omega)}
+C_{\Omega}\lVert r_2\rVert_{L^2(\Omega)}\bigr)\,
\lVert Aq\rVert_{L^2(\Omega)}
\leq
C\,\lVert r\rVert_{\mathcal Q}\,\mathrm{S}.
\end{align*}
where $C:=\sqrt{2}\max\{1,C_{\Omega}\}$, which implies $\mathrm{S} \leq C\,\lVert r\rVert_{\mathcal Q}$. In particular, $\lVert Aq\rVert_{L^2(\Omega)} \leq C\lVert r\rVert_{\mathcal Q}$ and
$\alpha^{-1/2}\lVert\chi_{\mathcal I_{p_{k}}}q\rVert_{L^2(\Omega)} \leq C\lVert r\rVert_{\mathcal Q}$. Using the latter, we get
\begin{align*}
\lVert Av\rVert_{L^{2}(\Omega)}
\leq
\lVert r_{2}\rVert_{L^{2}(\Omega)}
+\alpha^{-1}
\lVert\chi_{\mathcal I_{p_{k}}}q\rVert_{L^{2}(\Omega)}
\leq
C\,\bigl(1+\alpha^{-1/2}\bigr)\lVert r\rVert_{\mathcal Q}.
\end{align*}
Finally, elliptic regularity and the preceding bounds yield
\begin{align*}
\lVert v\rVert_{H^2(\Omega)}^2+\lVert q\rVert_{H^2(\Omega)}^2
&\leq
c_{\mathrm{ell}}^{2}\bigl(\lVert Av\rVert_{L^{2}(\Omega)}^{2}
+\lVert Aq\rVert_{L^{2}(\Omega)}^{2}\bigr)
\leq
c_{\mathrm{ell}}^{2}C^{2}
\Bigl[\bigl(1+\alpha^{-1/2}\bigr)^{2}+1\Bigr]
\lVert r\rVert_{\mathcal Q}^{2}
\\
&\leq
3\,c_{\mathrm{ell}}^{2}C^{2}\bigl(1+\alpha^{-1}\bigr)
\lVert r\rVert_{\mathcal Q}^{2}
=
c\,\frac{1+\alpha}{\alpha}\,
\mathcal A^{\mathrm{GN}}[w_k]\bigl((v,q),(v,q)\bigr),
\end{align*}
with $c:=3c_{\mathrm{ell}}^{2}C^{2}$ independent of $\alpha$ and $\mathcal I_{p_{k}}$.
\end{proof}
\noindent 
Thus, the continuous Gauss--Newton equation is well-posed
for each $\alpha>0$. The estimate \eqref{eq:elliptic-GN-coercivity}, however, does not assert uniform coercivity as
$\alpha\downarrow0$. 

Specializing \eqref{solver:residual-jacobian} and \eqref{solver:gramian} to the present setting yields the matrices
\begin{align*}
\mathrm J_R(\xi)
&=
\begin{bmatrix}
\mathrm J_y(\theta) & -\mathrm J_{\Delta p}(\psi)\\
-\mathrm J_{\Delta y}(\theta) & -\alpha^{-1}\mathrm J_{\chi_{\mathcal I_{p_\psi}}p}(\psi)
\end{bmatrix},
\qquad
\widehat{\mathrm G}^{\mathrm{GN}}(\xi)
=
\mathrm J_R(\xi)^\top\mathcal W\,\mathrm J_R(\xi).
\end{align*}

\subsection{Optimal control with state constraints}

We consider the extension of \eqref{elliptic OCP} to the case of (unilateral) state constraints,
\begin{equation}\label{elliptic OCP state}
\begin{aligned}
 \underset{(y,u) \in Y\times U}{\min} \ J(y,u):&= \frac{1}{2}\lVert \mathcal{E} y - y_{d} \rVert_{L^{2}(\Omega)}^{2} + \frac{\alpha}{2}\lVert u\rVert_{L^{2}(\Omega)}^{2} \\ &\text{s.t.} \ \ Ay - Bu = f, \quad   \mathcal{E} y \leq y_b,
\end{aligned}
\end{equation}
where $f \in L^{2}(\Omega)$, and $A : Y \to Y^\ast$ is defined by $A = -\Delta$ and interpreted in the variational sense specified later. The operator $B : U \to P^\ast$ remains unchanged and is given by \eqref{B operator}. In contrast to control constraints, pointwise state constraints lead to a less regular optimality system. In particular, the multiplier associated with the state constraint is in general a Borel measure, which reduces the regularity of the adjoint equation; cf. \cite{de2015numerical, hinze2008optimization}. We therefore replace \eqref{elliptic OCP state} by its Moreau--Yosida regularization. For $\gamma \in \mathbb{R}_{+}$, we define the regularized objective
\begin{align*}
J_\gamma(y,u)
=
\frac{1}{2} \lVert \mathcal{E}y-y_d \rVert_{L^2(\Omega)}^2
 +
\frac{\alpha}{2} \lVert u \rVert_{L^2(\Omega)}^2 
+
\frac{\gamma}{2} \lVert (\mathcal{E} y-y_b)^+ \rVert_{L^2(\Omega)}^2
\end{align*}
where $(r)^+=\max(r,0)$ is understood pointwise. The corresponding regularized multiplier $\lambda_{\gamma} \in L^{2}(\Omega)$ is given by $\lambda_{\gamma} = \gamma ( \mathcal{E}y- y_{b})^{+},$ and approximates the possibly singular multiplier of the original problem. 

The optimality system for the Moreau--Yosida regularized state-constrained problem reads: find a triple $(y^\star_{\gamma}, u^\star_{\gamma}, p^\star_{\gamma})\in Y\times U\times P$ such that 
\begin{subequations}\label{opt state con}
\begin{align}
\quad 
        & \mathcal{E}^{\ast} (\mathcal{E}y^{\star}_\gamma-y_{d}) 
        + \gamma \,  \mathcal{E}^{\ast}(\mathcal{E}y_\gamma^\star - y_b)^+
        + A^{\ast} p^{\star}_\gamma = 0 
        && \mathrm{in} \ \  Y^{\ast}, \label{eq:adjoint sc} \\[0.25em]
\quad 
        & \alpha u^\star_\gamma - B^*p^\star_\gamma = 0
        && \mathrm{in} \ \  U, \label{eq:optimality sc} \\[0.25em]
\quad 
        & Ay^{\star}_\gamma - B u^{\star}_\gamma - f = 0
        && \mathrm{in} \ \  P^{\ast}. \label{eq:state sc}
\end{align}
\end{subequations}
We note that control constraints can be incorporated in the same way as in the previous section, and bilateral state constraints can be treated by adding the corresponding Moreau-Yosida penalty. To simplify notation, we omit the subscript $\gamma$ on the iterates.

In the present distributed control setting, it is advantageous to reduce \eqref{opt state con} to a single equation. Since the control is unconstrained in
\eqref{elliptic OCP state}, the gradient equation gives
$u=\alpha^{-1}B^\ast p$. Substitution into the state equation yields
\begin{align}
\alpha^{-1}BB^\ast p = Ay-f.
\end{align}
Assuming that $BB^\ast$ is continuously invertible on the relevant range, we obtain
\begin{align}
p=\alpha(BB^\ast)^{-1}(Ay-f).
\end{align}
Inserting the above expression into the adjoint equation, \eqref{opt state con} is reduced to a nonlinear equation for the state variable
\begin{align}\label{state const Newton residual}
F_{\gamma}(y)
:=
\mathcal{E}^{\ast}(\mathcal{E}y-y_{d})
+
\gamma\,\mathcal{E}^{\ast}(\mathcal{E}y-y_b)^{+}
+
\alpha\,A^{\ast}(BB^{\ast})^{-1}(Ay-f)
=0 .
\end{align}
For fixed $\gamma>0$, we solve this equation by a semismooth Newton method. Given the current iterate $y_k$, we define the approximate active state set by $\mathcal A_k
:=
\{x\in\Omega \, : \, \mathcal{E}y_k(x)>y_b(x)\}.$ The Newton derivative of the Moreau--Yosida term is obtained in a standard way by replacing the derivative of the positive-part map by the characteristic function $\chi_{\mathcal A_k}$; cf. \cite{hintermuller2002primal}. Hence, the update $\delta y_k$ is determined from
\begin{align}\label{semismooth NN state constraints}
D F_{\gamma}(y_k)\delta y_k
=
-F_{\gamma}(y_k),
\end{align}
where the Newton derivative $D F_{\gamma}(y_k)$ at the current iterate is given by
\begin{align}\label{state const NO}
D F_{\gamma}(y_k)
=
M_k^{\ast}M_k
+
\alpha\,A^{\ast}(BB^{\ast})^{-1}A .
\end{align}
Here $M_k:Y\to H$ is the weighted operator defined by
\begin{align}
M_k y := \sqrt{b_k}\,\mathcal{E}y, \quad b_k(x):=1+\gamma\chi_{\mathcal A_k}(x).
\end{align}
In particular, $b_k\in L^\infty(\Omega)$ and $b_k\geq 1$.

With the preceding rather formal derivations, we now give the semismooth Newton equation \eqref{semismooth NN state constraints} a variational meaning. We use the domain $D_A$ from \eqref{eq:state-recovery-domain}, which here equals $\{v\in Y:Av\in\operatorname{ran}B\}$, and introduce the bilinear form
\begin{align}\label{state const bf}
\mathcal{A}_{\gamma, k}(v,w)
:=\langle M_{k}v,M_{k}w\rangle_{L^2(\Omega)}  + \alpha \langle Av,Aw\rangle_B,
\end{align}
with the inner product
\begin{align*}
\langle r,s  \rangle_{B} = \langle B^{-1}\,r, B^{-1}\,s \rangle_{L^{2}(\Omega)}, \quad r,s \in\mathrm{ran} \, B.
\end{align*}
In our case, $\mathrm{ran} \, B$ can be identified with $L^{2}(\Omega)$ as a subset of $Y^{\ast}$. Thus, the condition $Av \in \mathrm{ran} \,B$ reduces to $Av \in L^2(\Omega)$. For $A = -\Delta$ with homogeneous Dirichlet boundary conditions and sufficiently regular $\Omega$, this yields $v \in D_{A}=H^2(\Omega)\cap H_0^1(\Omega)$. In the following, $D_A$ is equipped with the $H^2(\Omega)$ norm.

The variational Newton equation reads: find
$\delta y_k\in D_A$ such that
\begin{align}\label{eq:state-newton-variational}
\mathcal A_{\gamma,k}(\delta y_k,w)
=-\langle F_\gamma(y_k),w\rangle_{D_A^\ast,D_A},
\quad\forall w\in D_A, 
\end{align}
where $F_\gamma(y) \in D_A^\ast$ is defined by
\begin{align*}
\langle F_\gamma(y),w\rangle_{D_A^\ast,D_A}
={}\langle y-y_d+\gamma(y-y_b)^+,w\rangle_{L^2(\Omega)}
+\alpha\langle Ay-f,Aw\rangle_{L^2(\Omega)}.
\end{align*}
Clearly, the bilinear form $\mathcal A_{\gamma,k}$ is continuous on
$D_A$, since
$\lVert b_k\rVert_{L^\infty(\Omega)}\leq 1+\gamma$ and both
$\mathcal E$ and $A$ are bounded on $D_A$. Moreover,
\begin{align*}
\mathcal A_{\gamma,k}(v,v)
\geq
\alpha\lVert Av\rVert_{L^2(\Omega)}^2
\geq
\frac{\alpha}{C_{\mathrm{reg}}^2}
\lVert v\rVert_{H^2(\Omega)}^2, \quad \forall{v} \in D_A,
\end{align*}
where the second inequality follows from elliptic regularity. Hence,
$\mathcal A_{\gamma,k}$ is coercive on $D_A$. The Lax--Milgram lemma yields the existence of a
unique solution to \eqref{eq:state-newton-variational}.

We next Galerkin-project \eqref{eq:state-newton-variational} onto
$T_{\theta_k}\mathcal M\subset D_A$. Writing
$\delta y_{\theta_k}=\mathrm d y_{\theta_k}\delta\theta_k$
and testing with the state tangent vectors gives
\begin{align}\label{eq:state-parameter-system}
\mathrm G_{\gamma,k}(\theta_k)\delta\theta_k
=-\mathrm g_{\gamma,k}(\theta_k),
\end{align}
where $(\mathrm G_{\gamma,k}(\theta_k))_{ij}
=\mathcal A_{\gamma,k}(\partial_{\theta_j}y_{\theta_k}, \partial_{\theta_i}y_{\theta_k})$ and $(\mathrm g_{\gamma,k}(\theta_k))_i
=\langle F_\gamma(y_{\theta_k}),
\partial_{\theta_i}y_{\theta_k}\rangle_{D_A^\ast,D_A}$. The discrete Gramian and load vector are given by
\begin{equation}\label{eq:state-quadrature-system}
\begin{aligned}
\widehat{\mathrm G}_{\gamma,k}(\theta_k)
&=\mathrm J_{M_k y}^{\top}\mathcal W\,\mathrm J_{M_k y}
 +\alpha\mathrm J_{\Delta y}^{\top}\mathcal W\,\mathrm J_{\Delta y}, \\
 \widehat{\mathrm g}_{\gamma,k}(\theta_k)&=\mathrm J_y^{\top}\mathcal W\,\mathrm{ev}_S
 \bigl[y_{\theta_k}-y_d+\gamma(y_{\theta_k}-y_b)^+\bigr]+\alpha\mathrm J_{\Delta y}^{\top}\mathcal W\,
 \mathrm{ev}_S\bigl[\Delta y_{\theta_k}+f\bigr].\notag
\end{aligned}
\end{equation}
where $(\mathrm J_{M_k y})_{ij}
:=\sqrt{b_k(x^{(i)})}\,\partial_{\theta_j}y_{\theta_k}(x^{(i)})$. We solve the regularized system
\begin{align}\label{eq:state-regularized-system}
\bigl(\widehat{\mathrm G}_{\gamma,k}(\theta_k)+\mu_k\mathrm I_{N_y}\bigr)
\delta\theta_k=-\widehat{\mathrm g}_{\gamma,k}(\theta_k),
\end{align}
where $\mu_k>0$, and set $\theta_{k+1}=\theta_k+\eta_k\delta\theta_k$. The control and multiplier are recovered by $u_\theta=-\Delta y_\theta-f$ and $\lambda_{\gamma,\theta}=\gamma(y_\theta-y_b)^+$.

\subsection{Presentation of the numerical examples}

All numerical experiments are performed on an NVIDIA A100 GPU. Unless stated otherwise, for each metric of interest, we report the median over 10 independent runs. Additional convergence curves are provided in the supplementary material, showing that Newton-type methods attain accuracies close to those reported in the tables below within substantially fewer iterations. The numerical solver and all supporting data required to reproduce the presented results are available at \url{https://github.com/detzer0/func_pde}.


\subsubsection{Example 1: control constraints}

We first consider an example with manufactured solution on $\Omega=(0,1)^d$.
The state equation is $-\Delta y=u+f$ with homogeneous
Dirichlet boundary conditions, and the control bounds are
$u_a=-0.25$ and $u_b=0.25$. We prescribe
\begin{align*}
y^\star(x)=p^\star(x)
=\prod_{j=1}^{d}\sin(2\pi x_j), \qquad
u^\star(x)
=\min\{u_b,\max\{u_a,\alpha^{-1}p^\star(x)\}\}.
\end{align*}
Choosing $f=-\Delta y^\star-u^\star$ and
$y_d=y^\star-\Delta p^\star$ ensures that
$(y^\star,u^\star,p^\star)$ satisfies the optimality system \eqref{OPT system}.
We consider $d=2$ with $\alpha=1$ and $d=5$ with $\alpha=0.25$.

In \eqref{solver:ansatz}, we set
$l(x)=\prod_{j=1}^d4x_j(1-x_j)$ and
$\Phi_y=\Phi_p=\mathrm{id}$.
Each network has architecture $d\to128\to1$, giving
1026 and 1794 trainable parameters in total for $d=2$
and $d=5$, respectively.
We use $N_\Omega=5000$ and $N_\Omega=60{,}000$ collocation
points, respectively.
Both Newton-type methods use 1000 iterations for $d=2$
and 2000 iterations for $d=5$, with damping $10^{-5}$
and backtracking line search.
Adam is run for 50{,}000 iterations.
Relative $L^2$ errors are estimated against the analytical
solution on independent sets of 50{,}000 and 200{,}000
uniformly sampled points.

Table~\ref{tab:ablation-example_1} summarizes the results
for $d=2$ and $d=5$. In both configurations, Gauss--Newton
and Newton--Schur achieve comparable accuracy and substantially
outperform Adam in both accuracy and computational time.
Newton--Schur requires less computational time than
Gauss--Newton.

\begin{table}[!htbp]
  \centering
  \small
  \setlength{\tabcolsep}{3pt}
  \renewcommand{\arraystretch}{1.12}
  \begin{tabular}{|c|l|r|r|r|r|}
    \hline
    $d$ & Method & State error & Control error
    & \shortstack{Merit value} & Time [s] \\
    \hline
    2 & Gauss--Newton
    & 4.07e-07 & 5.25e-07 & 4.60e-08 & 5.4 \\
    \hline
      & Newton--Schur
    & 3.81e-07 & 5.96e-07 & 5.57e-08 & 4.9 \\
    \hline
      & Adam (penalty)
    & 2.88e-04 & 3.14e-04 & 4.45e-03 & 60.0 \\
    \hline\hline
    5 & Gauss--Newton
    & 4.15e-03 & 8.40e-03 & 1.35e-01 & 158.9 \\
    \hline
      & Newton--Schur
    & 4.38e-03 & 8.36e-03 & 1.44e-01 & 119.4 \\
    \hline
      & Adam (penalty)
    & 2.70e-02 & 4.69e-02 & 4.91e+00 & 625.0 \\
    \hline
  \end{tabular}
  \caption{Example 1: medians over 10 seeds of final relative
  $L^2$ errors, validation merit, and optimizer
  wall-clock time. The configurations use $\alpha=1$ for
  $d=2$ and $\alpha=0.25$ for $d=5$.}
  \label{tab:ablation-example_1}
\end{table}

\begin{figure}[!htbp]
    \centering
    \includegraphics[width=\linewidth]
    {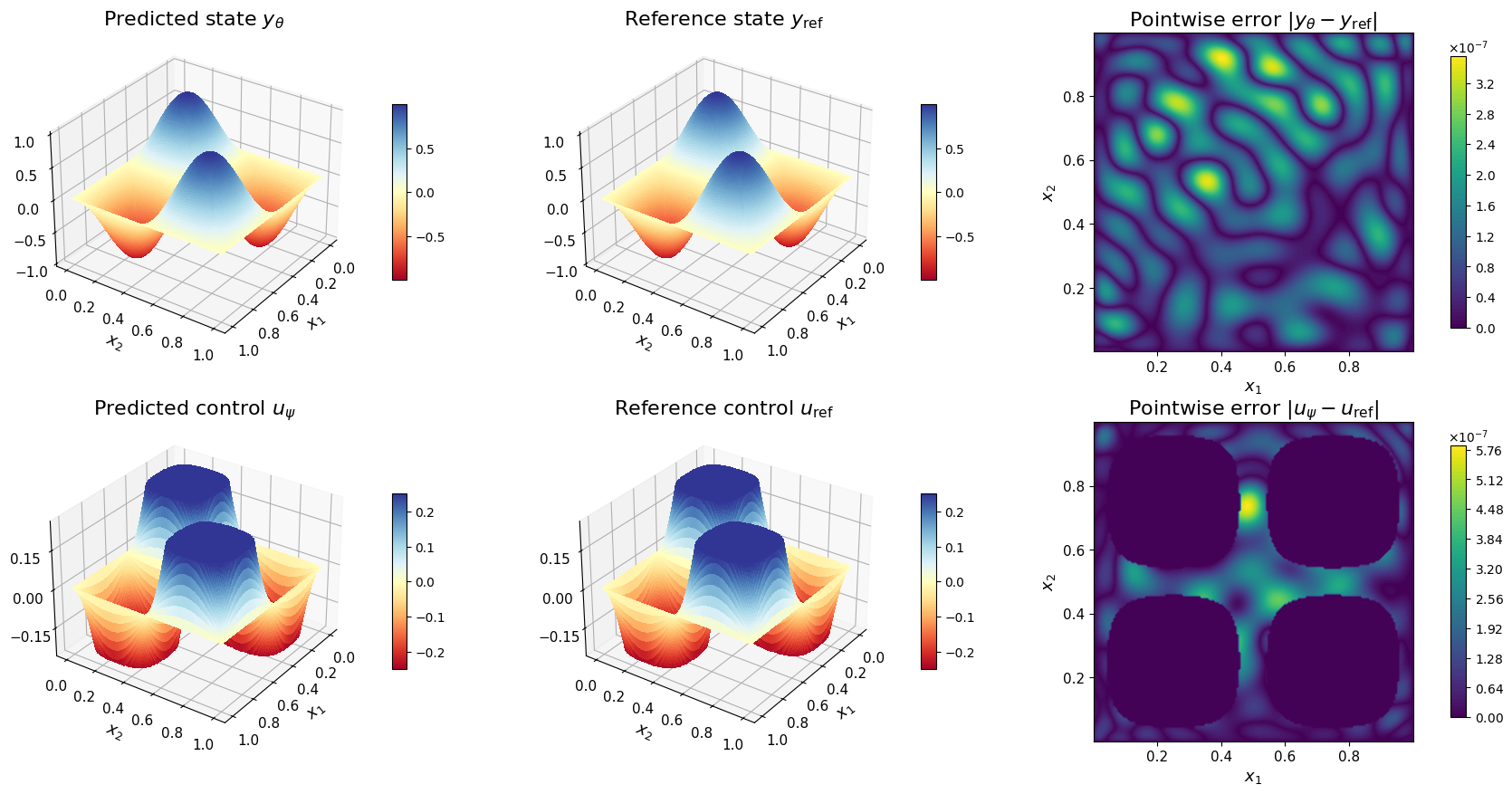}
    \vspace{-25pt}
    \caption{Example 1, $d=2$: Gauss--Newton and analytical
    solutions for the state (top) and control (bottom),
    with pointwise absolute errors in the right column.}
    \label{fig:manufactured-solutions}
\end{figure}

\subsubsection{Example 2: control constraints}

We consider the benchmark from
\cite[Section~5.1.1]{bergounioux2000comparison} on
$\Omega=(0,1)^2$, governed by $-\Delta y=u$ with homogeneous
Dirichlet boundary conditions and the unilateral control
constraint $u\leq0$. The desired state is given by $y_d(x_1,x_2)
=\frac{1}{6}e^{2x_1}\sin(2\pi x_1)\sin(2\pi x_2).$ 

We use \eqref{solver:ansatz} with
$l(x)=16x_1(1-x_1)x_2(1-x_2)$ and 16 Fourier frequencies
per network. Each network has architecture $32\to32\to1$,
giving 2178 trainable parameters in total. We use $N_\Omega=5000$ uniformly sampled
collocation points, held fixed throughout each run. Gauss--Newton and Newton--Schur use 1000 iterations,
damping $10^{-4}$, and backtracking line search.
Adam uses 50{,}000 iterations with initial learning rate
$10^{-3}$, halved every 5000 iterations.
Relative $L^2$ errors are evaluated against the corresponding
finite-element reference solutions.

\begin{figure}[!htbp]
    \centering
    \includegraphics[width=\linewidth]
    {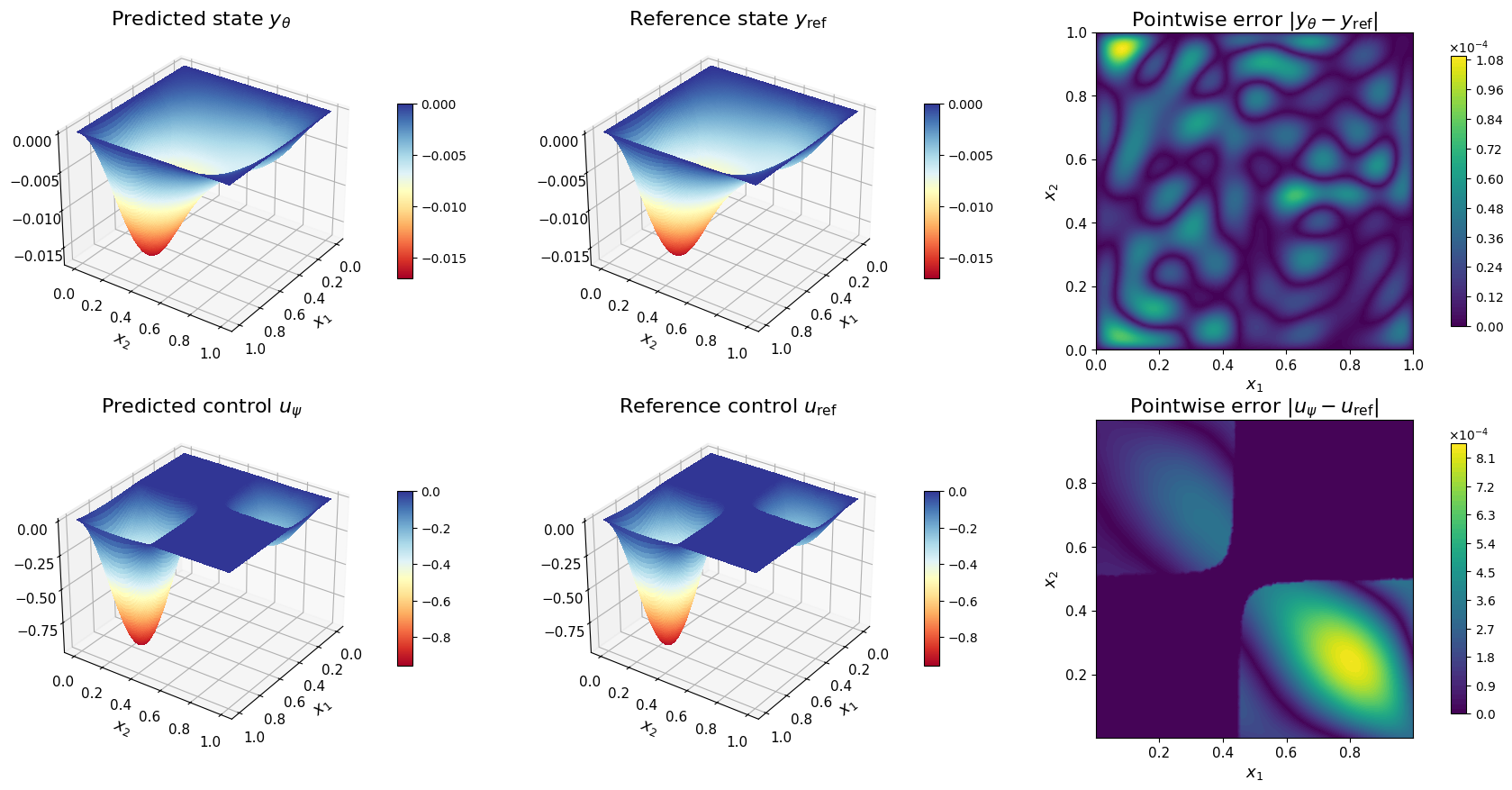}
    \vspace{-25pt}
    \caption{Example 2, $\alpha=10^{-2}$: Newton (Schur)
    and reference solutions for the state (top) and
    control (bottom), with pointwise absolute errors
    in the right column.}
    \label{fig:control-solutions}
\end{figure}

Both Newton-type methods achieve higher accuracy than Adam
at much lower cost; see
Table~\ref{tab:ablation-example_2}.
We further investigate the robustness of the methods as
the control cost parameter $\alpha$ decreases.
Newton--Schur exhibits better performance as
$\alpha\downarrow0$, consistently delivering accurate solutions, whereas the accuracy of
Gauss--Newton and Adam deteriorates.
This behavior is consistent with the term
$C(p)C(p)^\ast=\alpha^{-1}B\chi_{\mathcal I_{p}}B^\ast$, which enters
quadratically in the Gauss--Newton formulation
\eqref{GN components}, whereas the Schur complement
\eqref{Schur complement} retains its linear dependence
on $\alpha^{-1}$.
The same reasoning applies to Adam, since the Gauss--Newton
matrix contributes to the Hessian of the least-squares loss,
and its ill-conditioning affects the
convergence of first-order methods \cite{RyckBMB24}. A representative numerical solution for $\alpha=10^{-2}$ is shown in Fig.~\ref{fig:control-solutions}.
\begin{table}[!htbp]
  \centering
  \small
  \setlength{\tabcolsep}{3pt}
  \renewcommand{\arraystretch}{1.12}
  \begin{tabular}{|l|l|r|r|r|r|}
    \hline
    & & \multicolumn{4}{c|}{Control cost parameter $\alpha$} \\
    \cline{3-6}
    Method & Quantity
    & $10^{-2}$ & $10^{-3}$ & $10^{-4}$ & $10^{-5}$ \\
    \hline
    Gauss--Newton & State error
    & 1.06e-03 & 3.26e-03 & 5.00e-02 & 2.03e-01 \\
    \hline
    & Control error
    & 9.35e-04 & 2.77e-03 & 5.52e-02 & 3.96e-01 \\
    \hline
    & \shortstack[l]{Merit value}
    & 1.69e-07 & 4.83e-06 & 1.09e-04 & 8.95e-03 \\
    \hline
    & Time [s]
    & 11.5 & 11.5 & 11.6 & 12.0 \\
    \hline\hline
    Newton--Schur & State error
    & 1.10e-03 & 7.76e-04 & 5.81e-04 & 3.74e-03 \\
    \hline
    & Control error
    & 9.38e-04 & 7.91e-04 & 6.12e-04 & 2.57e-03 \\
    \hline
    & \shortstack[l]{Merit value}
    & 1.96e-07 & 1.01e-05 & 1.64e-03 & 6.68e-02 \\
    \hline
    & Time [s]
    & 8.2 & 8.2 & 8.5 & 8.6 \\
    \hline\hline
    Adam (penalty) & State error
    & 3.38e-03 & 1.39e-01 & 9.98e-01 & 9.99e-01 \\
    \hline
    & Control error
    & 2.46e-03 & 1.15e-01 & 1.00e+00 & 1.00e+00 \\
    \hline
    & \shortstack[l]{Merit value}
    & 3.04e-05 & 9.81e-04 & 1.32e-02 & 1.95e-02 \\
    \hline
    & Time [s]
    & 59.9 & 60.1 & 59.9 & 59.9 \\
    \hline
  \end{tabular}
  \caption{Example 2: medians over 10 seeds of final relative
  $L^2$ errors, validation merit, and optimizer
  wall-clock time for varying $\alpha$.}
  \label{tab:ablation-example_2}
\end{table}

\subsubsection{Example 3: state constraints}

We consider \eqref{elliptic OCP state} with the data of
\cite[Example~1]{hintermuller2009moreau}.
The domain is $\Omega=(0,1)^2$, the state equation is
$-\Delta y=u$ with homogeneous Dirichlet boundary conditions,
and $\alpha=0.1$, $y_b=0.01$, $y_d(x_1,x_2)=10(\sin(2\pi x_1)+x_2)$. 
We use the state component of \eqref{solver:ansatz} with
$l(x)=x_1(1-x_1)x_2(1-x_2)$, 16 Fourier frequencies,
and architecture $32\to32\to1$, giving 1089 trainable
parameters. 

We discretize \eqref{eq:state-parameter-system} using $N_\Omega=248{,}004$ interior points of a fixed uniform
grid and perform 2500 updates of \textcolor{blue}{\eqref{eq:state-regularized-system}} with damping
$10^{-5}$ and unit step size. The penalty parameter is
increased according to $ \gamma_k=10^{\,2+6\min\{(k-1)/1999,\,1\}}$, $k=1,\ldots,2500$. Hence, $\gamma$ increases from $10^2$ to $10^8$ over the
first 2000 updates and remains fixed for the final 500.
Relative $L^2$ errors are approximated by root-mean-square ratios on the 16,641 nodes of a fixed
finite-element reference.

\begin{figure}[!htbp]
    \centering
    \includegraphics[width=\linewidth]
    {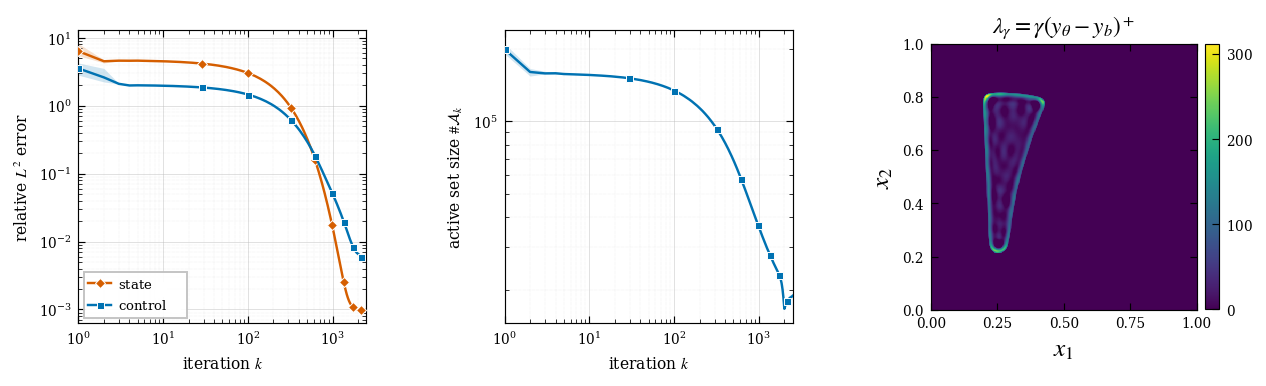}
    \caption{Example 3: relative $L^2$ errors (left),
    number of active points with $y_{\theta_k}(x_i)>y_b$
    (middle), and final multiplier
    $\lambda_\gamma=\gamma(y_\theta-y_b)^+$ (right).
    Curves show medians with interquartile bands over
    10 seeds.}
    \label{fig:state-convergence}
\end{figure}

\begin{figure}[!htbp]
    \centering
    \includegraphics[width=\linewidth]
    {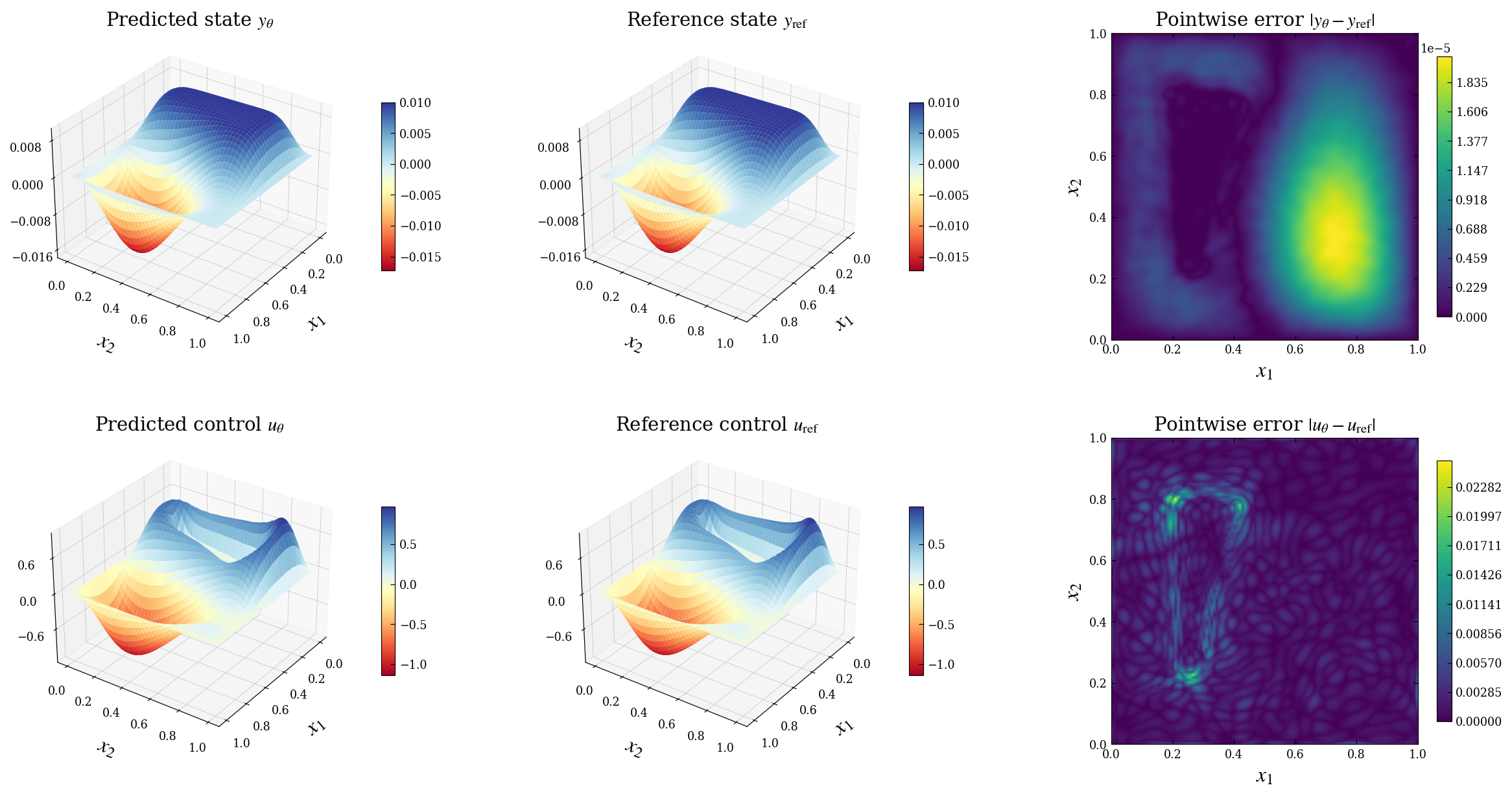}
    \caption{Example 3: predicted and reference states
    (top) and controls (bottom), with pointwise absolute
    errors in the right column.}
    \label{fig:state-solutions}
\end{figure}

Fig.~\ref{fig:state-convergence} shows the decrease in the
state and control errors and the overall reduction in the
number of active collocation points during continuation.
Table~\ref{tab:ablation-example_3} reports the
final accuracy, gridwise maximum constraint violation $\max_{1 \le i \le N_{\Omega}}
\bigl(y_{\theta}(x^{(i)}) - y_{b}\bigr)^{+}$,
and computational cost.
Observe that the regularized multiplier attains its largest values near
the boundary of the active region, where the most pronounced
control errors also occur in Fig.~\ref{fig:state-solutions}.

\begin{table}[!htbp]
  \centering
  \small
  \setlength{\tabcolsep}{3pt}
  \renewcommand{\arraystretch}{1.12}
  \begin{tabular}{|l|c|c|r|r|r|r|}
    \hline
    Method & $\alpha$ & $\gamma$
    & \shortstack{State\\error}
    & \shortstack{Control\\error}
    & \shortstack{Max.\\violation}
    & Time [s] \\
    \hline
    Newton & $0.1$ & $10^8$
    & 9.82e-04 & 5.22e-03 & 2.91e-06 & 259.2 \\
    \hline
  \end{tabular}
  \caption{Example 3: medians over 10 seeds of relative
  $L^2$ errors, gridwise maximum state-constraint violation,
  and optimizer wall-clock time.}
  \label{tab:ablation-example_3}
\end{table}

\subsubsection{Example 4: semilinear elliptic PDE}

We consider the semilinear
equation benchmark
\cite[Example~4.3]{dai2025solving}, 
\begin{align}\label{eq:nonlinear PDE}
-\Delta y+y+y^3=f+u \quad \text{in } \Omega,
\qquad y=g \quad \text{on } \partial\Omega,
\end{align}
where $\Omega=(0,1)^5$ and $\alpha=10^{-2}$.
The data $y_d$, $g$, and $f$ are chosen such that the exact
state and control are given by $y^\star(x)
=\sum_{j=1}^{4}e^{x_j(1-x_j)}\sin(\pi x_{j+1})
+e^{x_5(1-x_5)}\sin(\pi x_1)$ and $u^\star(x)=-\alpha^{-1}\prod_{j=1}^{5}x_j
(1+\cos(\pi x_j))$.

The Gauss--Newton formulation \eqref{GN direction} extends
directly to \eqref{eq:nonlinear PDE}; its derivation for this
problem is given in the supplement.
Unlike the high-dimensional problem in Example~1, preliminary tests with
networks of moderate size did not attain satisfactory accuracy for this problem.
We therefore use separate state and adjoint networks with
architecture $5\to128\to128\to128\to128\to1$ and
$\tanh$ activation, giving
$N=100{,}866$ trainable parameters.
Boundary conditions are imposed through penalty terms.

To accommodate this parameter count, we employ SPRING
\eqref{solver:spring} with the residual-space formulation
\eqref{solver:woodbury}.
We perform 5000 iterations with damping $\mu_k=10^{-5}$,
momentum $\beta=0.9$, and the norm-bounded step
$\eta_k=\min\{1,0.1/\lVert s_k\rVert_2\}$ in place of
backtracking.
Interior batches of size $b_\Omega\in\{256,512,1024\}$ and
boundary batches of size $b_{\partial\Omega}=128$ are sampled
independently and uniformly at each iteration.
Including both boundary residuals, the linear system has
dimension $2b_\Omega+2b_{\partial\Omega}$ rather than $N$.
The reported relative $L^2$ errors are evaluated against the analytical reference
on 200{,}000 independent uniformly sampled points.

\begin{table}[!htbp]
  \centering
  \small
  \setlength{\tabcolsep}{3pt}
  \renewcommand{\arraystretch}{1.12}
  \begin{tabular}{|l|r|r|r|}
    \hline
    & \multicolumn{3}{c|}{Interior mini-batch size $b_\Omega$} \\
    \cline{2-4}
     & $256$ & $512$ & $1024$ \\
    \hline
    State error
    & 1.76e-04 & 8.77e-05 & 2.22e-05 \\
    \hline
    Control error
    & 9.04e-03 & 6.06e-03 & 2.37e-03 \\
    \hline
    Merit value
    & 4.39e-04 & 1.77e-04 & 9.19e-06 \\
    \hline
    Time [s]
    & 66.6 & 134.2 & 372.4 \\
    \hline
  \end{tabular}
  \caption{SPRING at $d=5$: medians over 10 seeds of the final
  relative $L^2$ errors, validation merit, and optimizer
  wall-clock time for varying interior mini-batch size
  $b_\Omega$.}
  \label{tab:ablation-spring-batch}
\end{table}
Table~\ref{tab:ablation-spring-batch} shows that
larger batches improve accuracy at increased computational
cost, as expected, while optimizer times remain below $4\times10^2$ seconds. For comparison, we refer to \cite{dai2025solving}, where
the Adam-based methods applied to the corresponding problem
with $d=4$ attain state errors of order $10^{-4}$ and control
errors of order $10^{-2}$, with reported computing times of
approximately $4.4\times10^3$ and $5.1\times10^3$ seconds,
respectively, using the same A100 GPU model.

\begin{figure}[H]
\centering
\includegraphics[width=1\linewidth]{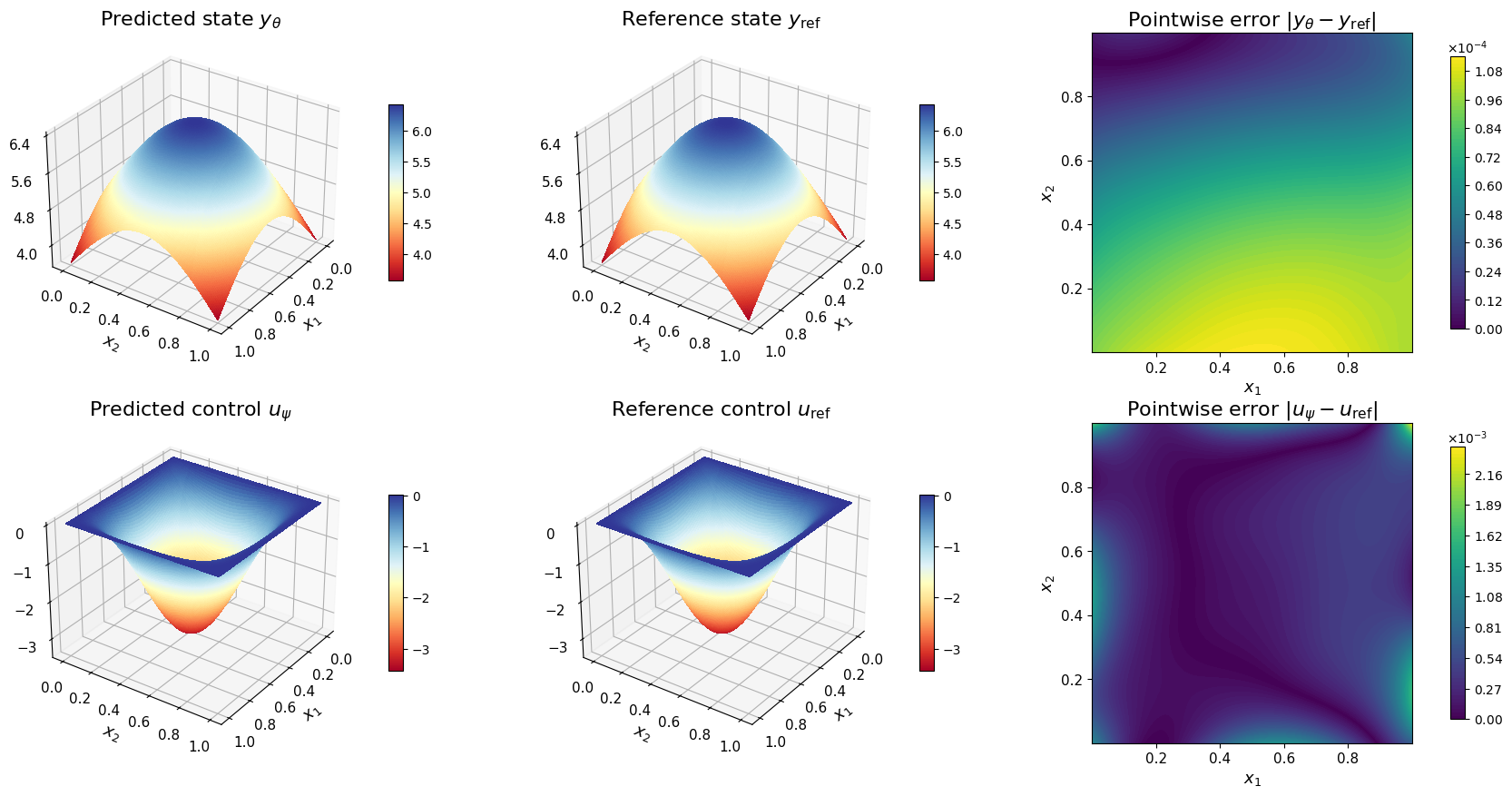}
\caption{Example 4, $d=5$, $\alpha=10^{-2}$: SPRING and analytical
solutions for the state (top) and control (bottom) on the cross section
$x_3=x_4=x_5=0.5$, with pointwise absolute errors.}
\label{fig:placeholder}
\end{figure}

\section{Conclusion}

In this work, we have developed Newton and Gauss--Newton methods for NN-parametrized PDE-constrained optimization following the principle of ``optimize-and-project''. The Newton method gives rise to a saddle-point problem whose neural discretization is not straightforward, as the underlying inf--sup condition is not necessarily preserved upon Galerkin projection onto the neural tangent space. To circumvent this difficulty, we have exploited the relatively simple structure of the continuous inf--sup condition to establish coercivity of the respective Schur complement, which then behaves well under neural discretization. The Gauss--Newton method, in turn, amounts to ``squaring'' the Newton system, yielding a coercive formulation for the elliptic control-constrained problems considered here. While both approaches perform well, Newton--Schur exhibits greater perfomance as the control cost parameter $\alpha$ decreases, which is consistent with the more favorable scaling of the Schur complement with respect to $\alpha^{-1}$. Furthermore, a randomized variant of the Gauss--Newton method shows good perfomance for the high-dimensional semilinear elliptic control problem. Overall, the substantial gains in accuracy and computational efficiency observed in comparison with Adam, a standard workhorse of deep learning, strongly argue in favor of function-space algorithmic design for learning problems involving PDEs.

\section*{Disclosure on AI Use}
The authors used ChatGPT (OpenAI) for grammar and spelling checks
and to assist with code organization and visualization.
The authors assume responsibility for all content.

\section{Supplementary material}

In this section we present additional numerical results complementing those reported in Section~\ref{sec:numerical_tests}. Furthermore, we detail the derivation of the Gauss--Newton scheme for the semilinear elliptic control problem in Example~4 and its numerical realization using the SPRING algorithm.

\subsection{Additional numerical results}

We provide additional convergence results for Examples~1, 2, and~4,
showing the relative $L^2$ errors in the state and control with respect
to the iteration number and wall-clock time. The experimental setup
follows that described in the main text.

\begin{figure}[!htbp]
    \centering
    \includegraphics[width=0.48\linewidth]{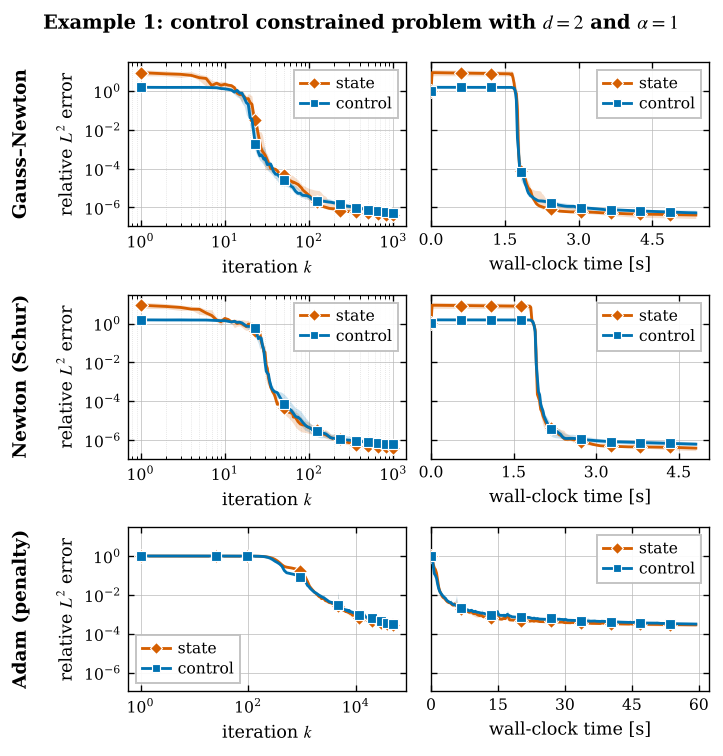}
    \hfill
    \includegraphics[width=0.48\linewidth]{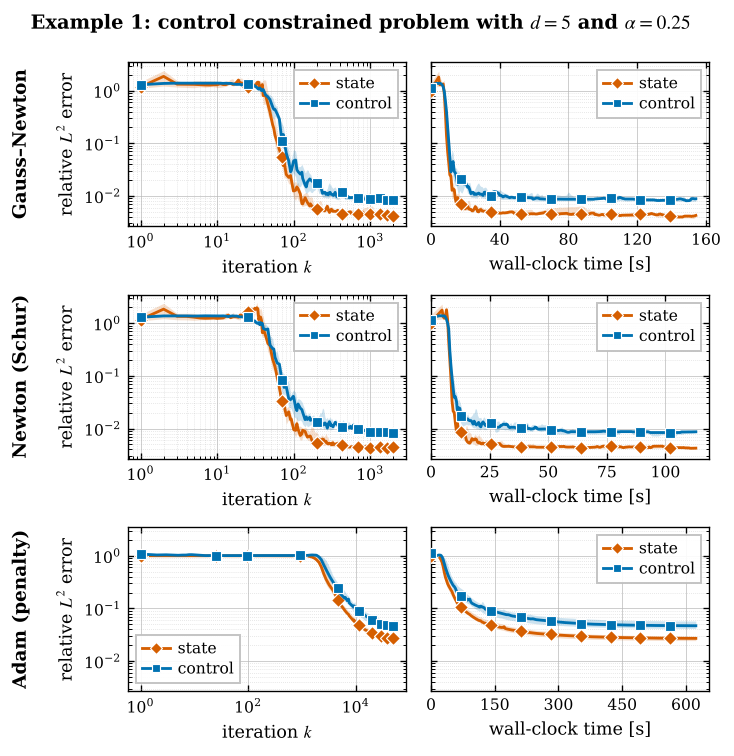}
    \caption{Convergence histories for Example~1.
    Left: $d=2$ and $\alpha=1$.
    Right: $d=5$ and $\alpha=0.25$.}
    \label{fig:sm_example_1_convergence}
\end{figure}

\begin{figure}[!htbp]
    \centering
    \includegraphics[width=0.48\linewidth]{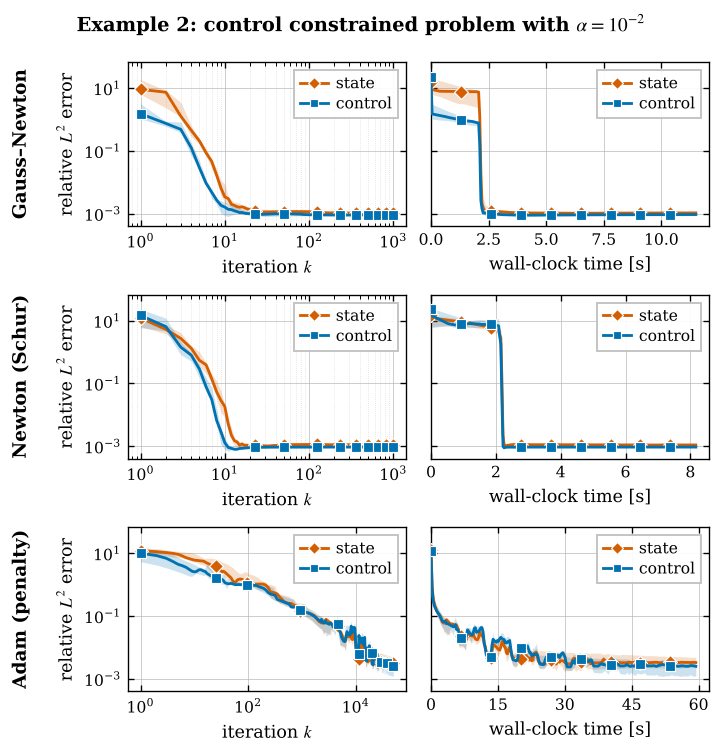}
    \hfill
    \includegraphics[width=0.48\linewidth]{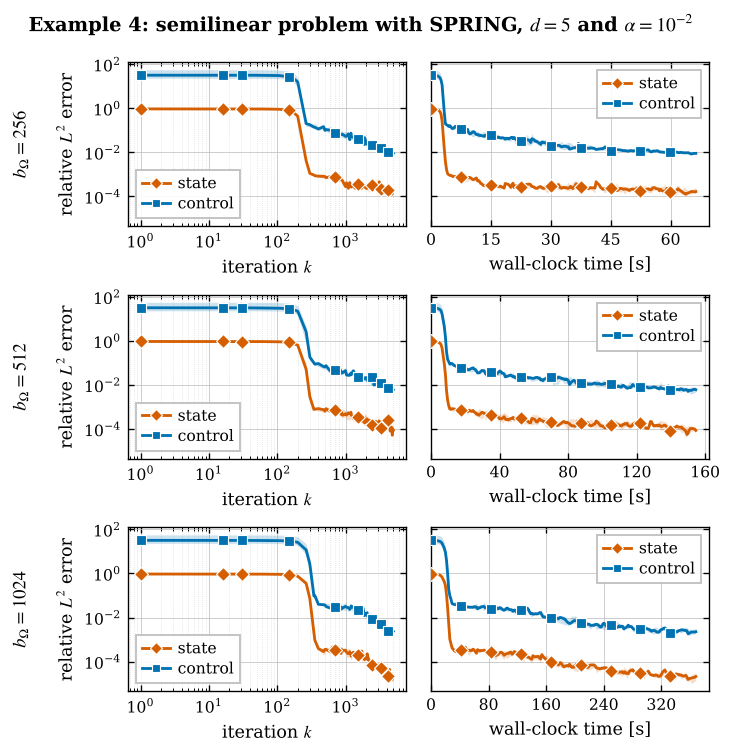}
    \caption{Convergence histories for Examples~2 and~4.
    Left: control-constrained elliptic problem with $d=2$ and
    $\alpha=10^{-2}$.
    Right: semilinear elliptic problem with $d=5$ and
    $\alpha=10^{-2}$, solved using SPRING for different
    batch sizes $b_{\Omega}$.}
    \label{fig:sm_examples_2_4_convergence}
\end{figure}

Figs.~\ref{fig:sm_example_1_convergence} and
\ref{fig:sm_examples_2_4_convergence} show that Gauss--Newton and
Newton--Schur attain errors close to those reported in the tables
of the main text within a few hundred iterations for Example~1
and within a few tens of iterations for Example~2.
A similar behavior is observed for SPRING in Example~4, although
further iterations improve accuracy, particularly for larger batch
sizes. These observations further highlight the computational
efficiency of the proposed methods, as comparable accuracy can be
achieved at a fraction of the reported computational cost.

\subsection{The semilinear optimal control problem}\label{sm:problem}
This supplement provides additional details on the numerical methodology employed in Example 4 of the main text. In particular, we describe the treatment of boundary conditions via soft constraints, the resulting residual and Jacobian assembly, and the application of the SPRING algorithm to the semilinear optimal control problem.

We consider the benchmark of \cite[Example~4.3]{dai2025solving} on
$\Omega = (0,1)^{5}$ with $\alpha = 10^{-2}$,
\begin{equation*}
    \underset{(y,u) \in Y \times U}{\min} \
    J(y,u) := \frac{1}{2}\lVert y - y_{d}\rVert_{L^{2}(\Omega)}^{2}
    + \frac{\alpha}{2}\lVert u \rVert_{L^{2}(\Omega)}^{2}
    \quad \text{s.t.} \quad
    A(y) - u - f = 0,
    \quad
    \restr{y}{\partial\Omega} = g,
\end{equation*}
with the semilinear state operator $A(y) := -\Delta y + \mathcal{N}(y)$,
where $\mathcal{N}(y) := y + y^{3}$ is the Nemitskii operator with $\mathcal{N}'(y) = 1 + 3y^{2}$ and $\mathcal{N}''(y) = 6y$.
With no control constraints, $U_{\mathrm{ad}} = U = L^{2}(\Omega)$, and the
optimality system reads: find $(y^{\star},u^{\star},p^{\star}) \in Y \times U
\times P$ such that
\begin{subequations}\label{sm:opt}
    \begin{align}
        \text{(adjoint equation)} \quad
        & -\Delta p^{\star} + \mathcal{N}'(y^{\star})\,p^{\star} + y^{\star} - y_{d} = 0
        && \text{in } \Omega, \label{sm:adjoint} \\[0.25em]
        \text{(control optimality)} \quad
        & \alpha u^{\star} - p^{\star} = 0
        && \text{in } \Omega, \label{sm:control} \\[0.25em]
        \text{(state equation)} \quad
        & -\Delta y^{\star} + \mathcal{N}(y^{\star}) - u^{\star} - f = 0
        && \text{in } \Omega, \label{sm:state}
    \end{align}
\end{subequations}
together with $\restr{y^{\star}}{\partial\Omega} = g$ and
$\restr{p^{\star}}{\partial\Omega} = 0$. Eliminating the control through
\eqref{sm:control}, that is $u^{\star} = \alpha^{-1}p^{\star}$, yields the
control-reduced optimality system
\begin{equation}\label{sm:kkt}
    \begin{aligned}
        R_{1}(y,p) &:= -\Delta p + \mathcal{N}'(y)\,p + y - y_{d} = 0
        && \text{in } \Omega, \\
        R_{2}(y,p) &:= -\Delta y + \mathcal{N}(y) - \alpha^{-1}p - f = 0
        && \text{in } \Omega,
    \end{aligned}
    \quad
    \restr{y}{\partial\Omega} = g,
    \quad
    \restr{p}{\partial\Omega} = 0 .
\end{equation}
Here $g \not\equiv 0$ while $\restr{p^{\star}}{\partial\Omega} = 0$, so the two
components carry different boundary data. Although these conditions could, in principle, be
enforced by the hard-constraint techniques, we use the
soft-constraint approach, for generality of the presentation and for a fair
comparison with \cite{dai2025solving}, appending the two boundary residual terms as further
residual blocks. With $w = (y,p)$, set
\begin{equation}\label{sm:res}
    R(w) := \bigl[\,R_{1}(y,p),\;\; R_{2}(y,p),\;\;
     \restr{y}{\partial\Omega} - g,\;\; \restr{p}{\partial\Omega}\,\bigr]^{\top},
    \quad
    E(w) = \tfrac12\lVert R(w)\rVert_{\mathcal Q}^{2},
\end{equation}
where the residual norm carries one weight per block,
\begin{equation}\label{sm:Qnorm}
    \lVert r \rVert_{\mathcal Q}^{2}
    = \rho_{1}\lVert r_{1}\rVert_{L^{2}(\Omega)}^{2}
    + \rho_{2}\lVert r_{2}\rVert_{L^{2}(\Omega)}^{2}
    + \beta_{y}\lVert r_{b,y}\rVert_{L^{2}(\partial\Omega)}^{2}
    + \beta_{p}\lVert r_{b,p}\rVert_{L^{2}(\partial\Omega)}^{2}.
\end{equation}
We use $(\rho_{1},\rho_{2},\beta_{y},\beta_{p}) = (100,1,100,100)$, where the weight on the adjoint residual is tied to the control cost, i.e., $\rho_{1} = \alpha^{-1}$, and $\beta_{y} = \beta_{p}$ is the boundary penalty of \cite{dai2025solving}.

At an iterate $w_{k} = (y_{k},p_{k})$, differentiating the
augmented residual in \eqref{sm:res} gives the block operator
\begin{equation}\label{sm:DR}
    DR(w_{k})
    = \begin{bmatrix}
        S_{k} & L_{k} \\[0.15em]
        L_{k} & -\alpha^{-1}\,\mathrm{id} \\[0.15em]
        \restr{(\,\cdot\,)}{\partial\Omega} & 0 \\[0.15em]
        0 & \restr{(\,\cdot\,)}{\partial\Omega}
      \end{bmatrix} .
\end{equation}
where the operator $S_k$ and the linearized
differential operator $L_k$ are defined by
\begin{equation}\label{sm:SL}
    S_{k} := 1 + \mathcal{N}''(y_{k})\,p_{k} = 1 + 6y_{k}p_{k},
    \qquad
    L_{k} := -\Delta + \mathcal{N}'(y_{k})
    = -\Delta + 1 + 3y_{k}^{2}.
\end{equation}
Together with the weighted residual norm \eqref{sm:Qnorm},
\eqref{sm:DR} determines the Gauss--Newton direction of the main text. Below we give only the corresponding problem-specific matrices for its neural network
discretization.

Let $\{x^{(i)}\}_{i=1}^{b_{\Omega}} \subset \Omega$ and
$\{x_{b}^{(i)}\}_{i=1}^{b_{\partial\Omega}} \subset \partial\Omega$ be the
interior and boundary points of the current batch, at which collocation gives
\begin{equation}\label{sm:Jentries}
    (\mathrm J_{y})_{ij} = \partial_{\theta_{j}}y_{\theta}(x^{(i)}),
    \quad
    (\mathrm J_{\Delta y})_{ij} = \partial_{\theta_{j}}\Delta y_{\theta}(x^{(i)}),
    \quad
    (\mathrm J_{b,y})_{ij} = \partial_{\theta_{j}}y_{\theta}(x_{b}^{(i)}),
\end{equation}
and $\mathrm J_{p}$, $\mathrm J_{\Delta p}$, $\mathrm J_{b,p}$ accordingly in
$\psi$. With
\begin{gather}
    \mathrm V_{k}
    = \operatorname{diag}\bigl(1 + 3y_{\theta_{k}}(x^{(i)})^{2}\bigr),
    \quad
    \mathrm S_{k}
    = \operatorname{diag}\bigl(1 + 6y_{\theta_{k}}(x^{(i)})\,
      p_{\psi_{k}}(x^{(i)})\bigr)
    \notag \\
    \mathrm J_{Sy} = \mathrm S_{k}\mathrm J_{y},
    \quad
    \mathrm J_{Ly} = -\mathrm J_{\Delta y} + \mathrm V_{k}\mathrm J_{y},
    \quad
    \mathrm J_{Lp} = -\mathrm J_{\Delta p} + \mathrm V_{k}\mathrm J_{p},
    \label{sm:images}
\end{gather}
and $(\mathrm R_{a})_{i} = R_{a}(w_{k})(x^{(i)})$ for $a = 1,2$,
$(\mathrm R_{b,y})_{i} = y_{\theta_{k}}(x_{b}^{(i)}) - g(x_{b}^{(i)})$,
$(\mathrm R_{b,p})_{i} = p_{\psi_{k}}(x_{b}^{(i)})$, the discrete residual and the
residual Jacobian are given by
\begin{equation}\label{sm:stack}
    \mathrm R(\xi) =
    \begin{bmatrix}
        \mathrm R_{1} \\ \mathrm R_{2} \\ \mathrm R_{b,y} \\ \mathrm R_{b,p}
    \end{bmatrix},
    \quad
    \mathrm J_{R}(\xi) =
    \begin{bmatrix}
        \mathrm J_{Sy} & \mathrm J_{Lp} \\
        \mathrm J_{Ly} & -\alpha^{-1}\mathrm J_{p} \\
        \mathrm J_{b,y} & 0 \\
        0 & \mathrm J_{b,p}
    \end{bmatrix}
    \in \mathbb R^{M \times N},
    \quad
    M = 2b_{\Omega} + 2b_{\partial\Omega} .
\end{equation}
The weights of \eqref{sm:Qnorm} and the quadrature weights are collected in
\begin{equation}\label{sm:W}
    \mathcal W = \operatorname{diag}\bigl(\rho_{1}\mathcal W_{\Omega},\,
    \rho_{2}\mathcal W_{\Omega},\, \beta_{y}\mathcal W_{\partial\Omega},\,
    \beta_{p}\mathcal W_{\partial\Omega}\bigr),
\end{equation}
where $\mathcal W_{\Omega} = b_{\Omega}^{-1}\mathrm I_{b_{\Omega}}$ and $\mathcal W_{\partial\Omega}
= b_{\partial\Omega}^{-1}\mathrm I_{b_{\partial\Omega}}$. The Gauss--Newton matrix and the gradient are given by
\begin{equation}\label{sm:Gblocks}
    \widehat{\mathrm G}^{\mathrm{GN}}(\xi)
    = \mathrm J_{R}(\xi)^{\top}\mathcal W\,\mathrm J_{R}(\xi),
    \qquad
    \nabla\widehat{\mathcal L}(\xi)
    = \mathrm J_{R}(\xi)^{\top}\mathcal W\,\mathrm R(\xi),
\end{equation}

The optimization follows Algorithm~\ref{sm:alg}; setting $\beta = 0$ recovers
the regularized Gauss--Newton direction on the current
batch.

\begin{algorithm}[H]
\caption{SPRING algorithm}
\label{sm:alg}
\begin{algorithmic}[1]
\Require $\xi_{0}$; weights $\rho_{1},\rho_{2},\beta_{y},\beta_{p}$; batch sizes
         $b_{\Omega},b_{\partial\Omega}$; damping $\mu_{k}>0$; momentum
         $0\le\beta<1$; step bound $\sqrt{C}>0$ and cap $\bar\eta$
\State $s_{-1} \gets 0$
\For{$k = 0,1,\dots,K-1$}
    \State draw $(x_{i})_{i=1}^{b_{\Omega}} \subset \Omega$ and
           $(x_{i}^{b})_{i=1}^{b_{\partial\Omega}} \subset \partial\Omega$
           independently and uniformly
           
    \State assemble $\mathrm R_{k}$, $\mathrm J_{R,k}$, $\mathcal W_{k}$ at $\xi_{k}$ from \eqref{sm:stack}
    \State solve $(\mathrm J_{R,k}\mathrm J_{R,k}^{\top}
           + \mu_{k}\mathcal W_{k}^{-1}) z_{k}
           = \mathrm R_{k} + \beta\,\mathrm J_{R,k}s_{k-1}$
           \hfill by Cholesky factorization
    \State $s_{k} \gets \bigl(\beta s_{k-1}
           - \mathrm J_{R,k}^{\top}z_{k}\bigr) \big/
           \sqrt{1 - \beta^{2(k+1)}}$
    \State $\eta_{k} \gets
           \min\bigl\{\bar\eta,\; \sqrt{C}/\lVert s_{k}\rVert_{2}\bigr\}$
    \State $\xi_{k+1} \gets \xi_{k} + \eta_{k}s_{k}$
           
\EndFor
\State \Return $y_{\theta_{K}}$, $p_{\psi_{K}}$ and
       $u_{K} = \alpha^{-1}p_{\psi_{K}}$
\end{algorithmic}
\end{algorithm}
\noindent
We use $K=5000$ iterations,
damping $\mu_k=10^{-5}$, momentum $\beta=0.9$, step-size cap
$\bar\eta=1$, and step bound $\sqrt{C}=0.1$. We refer to
\cite{guzman2026improving,goldshlager2024kaczmarz} for further details
on the SPRING algorithm.

\bibliographystyle{siamplain}
\bibliography{references}
\end{document}